\documentclass[12pt,reqno]{amsart}

\usepackage[T2A]{fontenc}
\usepackage[utf8]{inputenc}
\usepackage[english]{babel}
\usepackage{amsmath,amssymb,amsthm}
\usepackage[a4paper,margin=25mm]{geometry}
\usepackage{enumitem}

\DeclareMathOperator{\Der}{Der}
\DeclareMathOperator{\ad}{ad}
\DeclareMathOperator{\diver}{div}
\DeclareMathOperator{\ind}{ind}
\DeclareMathOperator{\codim}{codim}
\DeclareMathOperator{\rank}{rank}
\DeclareMathOperator{\Pf}{Pf}
\DeclareMathOperator{\Frac}{Frac}

\DeclareMathOperator{\Res}{Res}

\newcommand{\kk}{\boldsymbol{k}}
\newcommand{\kap}{\varkappa}
\newcommand{\dd}{\mathrm{d}}
\newcommand{\px}{\partial_x}
\newcommand{\py}{\partial_y}

\newtheorem{theorem}{Theorem}[section]
\newtheorem{lemma}[theorem]{Lemma}
\newtheorem{corollary}[theorem]{Сorollary}

\title[Symmetric invariants and the center of $U(W_2)$]
{Symmetric invariants and the center of the universal enveloping algebra of the modular Witt--Jacobson algebra $W_2$
}

 \author{Leonid Bedratyuk}
 \address{Khmelnytskyi National University,
 Instytutska St., 11, Khmelnytskyi, 29016, Ukraine}

\begin{document}
\begin{abstract}
Let $\kk$ be an algebraically closed field of characteristic $p>2$ and $L=W_2=\Der_{\kk}\bigl(\kk[x,y]/(x^p,y^p)\bigr)$. Using a differential realization of the coadjoint module, we construct two homogeneous symmetric invariants $I_1,I_2$ of degrees $p+1$ and $p(p-1)$. For them, we find central lifts $z_1,z_2\in U(L)$ with principal PBW symbols $I_1,I_2$. We prove the equalities
$$
S(L)^L=S(L)^p[I_1,I_2],
\qquad
Z(U(L))=Z_p[z_1,z_2],
$$
where $Z_p$ is the $p$-center of $U(L)$. Both algebras are free modules of rank $p^2$ over $S(L)^p$ and $Z_p$, respectively, and
$\operatorname{gr}Z(U(L))=S(L)^L$.
The proof of the generation of symmetric invariants uses a two-dimensional linear subspace of $L^*$, all nonzero points of which are regular, a comparison of the Jacobian form of the invariants with the form constructed from Pfaffian minors, and Skryabin's theorem. We formulate a general criterion for central lifting for finite-dimensional $\mathbb{Z}$-graded Lie algebras, based on Hopf operators and not requiring a restricted structure. For $W_2$, this criterion gives lifts of $I_1,I_2$ for $p\geq5$. In characteristic $3$, central lifts are constructed using the antipode and explicit corrections of lower PBW degrees.
\end{abstract}

\keywords{
Witt--Jacobson algebra,
symmetric invariants,
coadjoint representation,
center of the universal enveloping algebra,
$p$-center,
Hopf operators
}
\maketitle
\section{Introduction}

For a finite-dimensional Lie algebra $\mathfrak g$, two natural objects of study are the algebra of symmetric invariants $S(\mathfrak g)^{\mathfrak g}$ and the center $Z(U(\mathfrak g))$ of its universal enveloping algebra. Symmetric invariants are polynomial functions on $\mathfrak g^*$ invariant under the infinitesimal coadjoint action. Their structure is related to the geometry of the coadjoint representation, stabilizers of regular forms, and the index of the Lie algebra; see, for example, \cite{PanyushevYakimova2017}. The interest in the center of the enveloping algebra is motivated, in particular, by its role in representation theory \cite{StradeFarnsteiner1988}. On every finite-dimensional irreducible module over an algebraically closed field, central elements act by scalars, thereby determining a central character. This makes it possible to study irreducible representations by means of central reductions, although in general a central character does not determine an irreducible module uniquely. The corresponding questions in positive characteristic are considered, in particular, in the survey~\cite{Jantzen2004}.

In positive characteristic, these problems have a common feature: a substantial part of the invariants arises directly from the properties of $p$-th powers. The algebra $S(\mathfrak g)^{\mathfrak g}$ contains $S(\mathfrak g)^p$, while for a restricted Lie algebra the center $U(\mathfrak g)$ contains the $p$-center $Z_p(\mathfrak g)$ generated by the elements $e^p-e^{[p]}$. Thus, the main problem is to construct additional generators over these natural subalgebras and to prove the completeness of the resulting systems.

The relation between symmetric invariants and the center is provided by the Poincaré--Birkhoff--Witt filtration: the principal symbol of every central element is a symmetric invariant. However, the converse passage in positive characteristic is not automatic and requires a separate justification. Therefore, the construction of invariants and the determination of their central lifts form two interrelated but distinct parts of the problem; see also \cite{Topley2014}.

In this paper, we consider the Witt--Jacobson algebra
$$
L=W_2=
\Der_{\kk}\bigl(\kk[x,y]/(x^p,y^p)\bigr),
$$
where $\kk$ is an algebraically closed field of characteristic $p>2$. The index of a Lie algebra, that is, the minimum dimension of the stabilizer of a coadjoint form, is an important guide for us: it indicates how many additional nontrivial generators should be expected over the subalgebra of $p$-th powers. For $W_2$, it is known that
$
\ind W_2=2
$,
see \cite{Milner1975,Krylyuk1986}, and hence it is natural to look for two such generators. This result is an important prerequisite for the investigation, but by itself it does not provide an explicit description of the symmetric invariants. In this paper, we also give a direct computation of $\ind W_2$ within the chosen approach.

For the Witt algebra $W_1$, the center of the universal enveloping algebra was described in the works of Yakovlev and Ermolaev \cite{Yakovlev1972,Ermolaev1975}. At the same time, for the Witt--Jacobson algebras $W_n$ with $n>2$, a complete explicit description of the algebra of symmetric invariants and, in particular, of the center $Z(U(W_n))$ over the $p$-center is, to the best of our knowledge, still unavailable. For odd $n$, one nontrivial symmetric invariant was constructed in \cite{Bedratyuk1995}; however, this result does not provide a complete system of generators. Therefore, the problem of explicitly describing the center $Z(U(W_n))$ over the $p$-center for $n>2$ remains open.

The main result of the paper is the construction, for $n=2$, of two homogeneous invariants $I_1,I_2$ of degrees $p+1$ and $p(p-1)$ and central elements $z_1,z_2$ whose principal PBW symbols are $I_1,I_2$, respectively, such that
$$
S(L)^L=S(L)^p[I_1,I_2],
\qquad
Z(U(L))=Z_p(L)[z_1,z_2].
$$
Both algebras are free modules of rank $p^2$ over the corresponding base subalgebras: $S(L)^L$ over the subalgebra of $p$-th powers $S(L)^p$, and $Z(U(L))$ over the $p$-center $Z_p$. In addition, we prove the equality $\operatorname{gr}Z(U(L))=S(L)^L$, which establishes the precise relation between the obtained descriptions of the symmetric invariants and the center. For $S(L)^L$, we also obtain a presentation as a complete intersection and compute its Hilbert series.

The generation results, free bases, and the equality $\operatorname{gr}Z(U(L))=S(L)^L$ have also been established in the recent work of Ma and Premet~\cite{MaPremet2026}. The symmetric generators in that paper have the same degrees $p+1$ and $p(p-1)$. In addition, explicit relations between the central generators are given there, and the singularities of the center and its Azumaya locus are studied. Although the main exposition of that work concerns $p>3$, the case $p=3$, including the invariants and central lifts, is considered separately in~\cite[Subsec.~4.6]{MaPremet2026}. Our approach gives differential formulas for the invariants and a Hopf construction of their central lifts. The description of the center given here specifies its generators and a free basis over $Z_p$; explicit relations for the particular elements $z_1,z_2$ constructed in this paper are not written down.

The differential construction of the invariants develops the approach of the author's previous works \cite{Bedratyuk1993,Bedratyuk1994}. The coadjoint module is realized by differential $1$-forms with a twisted action of $L$. The invariants are represented as the coefficients of $x^{p-1}y^{p-1}$ in differential polynomials in the components of the universal form $\omega=g_1\,\dd x+g_2\,\dd y$. This coefficient is extracted by the functional $\kap$. The second invariant is obtained by applying $\kap$ to the $(p-1)$-st power of an auxiliary differential polynomial. This gives compact formulas instead of full coordinate expansions.

To prove the completeness of the constructed system of invariants, we use the geometry of coadjoint orbits. First, we show that the set of nonregular coadjoint forms has codimension at least $2$. Then, by comparing the Jacobian form $dI_1\wedge dI_2$ with the Pfaffian form of the skew-symmetric matrix of the coadjoint action, we prove that the set of points at which the differentials $dI_1,dI_2$ are linearly dependent coincides with the set of nonregular forms. Hence the Jacobian locus also has codimension at least $2$, which allows us to apply Skryabin's theorem \cite{Skryabin2002} and obtain a complete description of the algebra $S(L)^L$.

The central lifts are constructed using the Hopf algebra structure on $U(L)$. Iterated comultiplication and multiplication define operators from which we construct an equivariant operator $\mathcal Q_d$. It preserves the principal symbol of degree $d$ and lowers the PBW degree of the centrality defect. Combining this property with the integer grading gives the general criterion of Theorem~\ref{center-lifting-criterion}. In~\cite[Subsec.~3.3]{MaPremet2026}, an analogous lowering of the PBW degree of the error is obtained using operators constructed from the Baker--Campbell--Hausdorff formula. In our construction, the corresponding operator is defined directly by the Hopf algebra structure; the final argument in both approaches uses the integer grading.

The necessary definitions and the differential realization of the coadjoint module are given in Section~\ref{sec:preliminaries}. Sections~\ref{sec:construction}--\ref{sec:generation} are devoted to the construction of invariants, the study of regular forms, and the proof of the generation of $S(L)^L$. In Section~\ref{sec:enveloping-center}, we formulate a general criterion for central lifting, construct the elements $z_1,z_2$ for all $p>2$, and establish the structure of $Z(U(L))$ over the $p$-center.

\section{Preliminaries}
\label{sec:preliminaries}

In this section, we fix the main notation and the realization of the coadjoint module of the algebra $W_2$ by means of differential forms. We introduce universal coefficients, the functional $\kap$, and first variation operators, which will be used below to verify the invariance of the constructed polynomials.

\subsection{The modular Lie algebra $W_2$ and symmetric invariants}

Throughout the paper, $\kk$ denotes an algebraically closed field of characteristic $p>2$. Consider the algebra of truncated polynomials
$$
O_2=\kk[x,y]/(x^p,y^p).
$$
The derivations $\px,\py$ are well defined on $O_2$, since the characteristic of the field is equal to $p$. Every $\kk$-linear derivation of $O_2$ is uniquely represented in the form
$$
D=f_1\px+f_2\py,
\qquad f_1,f_2\in O_2.
$$
Denote
$$
L=W_2=\Der_{\kk}O_2.
$$
This is a simple restricted Lie algebra of Cartan type of dimension $2p^2$. The derivations
$$
x^iy^j\px,\qquad x^iy^j\py,
\qquad 0\leq i,j<p,
$$
form a basis of $L$. For two derivations
$$
D=f_1\px+f_2\py,
\qquad
E=e_1\px+e_2\py
$$
their commutator is equal to
\begin{equation}
\label{bracket}
[D,E]
=
\bigl(D(e_1)-E(f_1)\bigr)\px
+
\bigl(D(e_2)-E(f_2)\bigr)\py.
\end{equation}
The restricted structure on $L$ is defined by the $p$-mapping
$
D^{[p]}=D^p,
$
where the right-hand side is the $p$-fold composition of $D$ as a linear operator on $O_2$.

The adjoint action of $L$ extends by derivations to the symmetric algebra $S(L)$. Denote by
$$
S(L)^L
=
\{F\in S(L)\mid D\cdot F=0
\text{ for all }D\in L\}
$$
the algebra of symmetric invariants. The subalgebra of $p$-th powers will be denoted by $S(L)^p$. Since derivations annihilate $p$-th powers, we have $S(L)^p\subseteq S(L)^L$.

\subsection{Realization of the coadjoint module in the space of differential forms}

Denote by
$$
\Omega^1(O_2)=O_2\,\dd x\oplus O_2\,\dd y
$$
the module of differential $1$-forms. Define a linear functional
$$
\kap:O_2\longrightarrow\kk,
\qquad
\kap(H)=[x^{p-1}y^{p-1}]H,
$$
where $[x^{p-1}y^{p-1}]H$ denotes the coefficient of the monomial $x^{p-1}y^{p-1}$ in $H$. For
$$
\omega=g_1\,\dd x+g_2\,\dd y,
\qquad
D=f_1\px+f_2\py
$$
set
$$
\langle\omega,D\rangle
=
\kap\bigl(\omega(D)\bigr)
=
\kap(g_1f_1+g_2f_2).
$$
This pairing is nondegenerate: the bases $\{x^iy^j\}$ and $\{x^{p-1-i}y^{p-1-j}\}$ of the algebra $O_2$ are mutually dual with respect to the pairing $(a,b)\mapsto\kap(ab)$.

We denote by $\mathcal L_D$ the Lie derivative of differential forms; in particular,
$$
\mathcal L_D(g)=D(g),
\qquad
\mathcal L_D(\dd x)=\dd f_1,
\qquad
\mathcal L_D(\dd y)=\dd f_2.
$$
Consider the twisted action
$$
D\circ\omega
=
\mathcal L_D\omega+(\diver D)\omega,
\qquad
\diver D=\px f_1+\py f_2.
$$

\begin{theorem}[\cite{Krylyuk1984}]
The module $\Omega^1(O_2)$ with the action $\circ$ is isomorphic to the coadjoint $L$-module $L^*$. The isomorphism is defined by the pairing $\langle\omega,D\rangle$.
\end{theorem}

\subsection{Universal coefficients and the functional $\kap$}
\label{universal-algebra}

Introduce the polynomial algebra $
R=\kk[a_{ij},b_{ij}\mid 0\leq i,j<p]
$
and the algebra
$
A=R\otimes_{\kk}O_2
=R[x,y]/(x^p,y^p).
$
Consider the universal $1$-form
$
\omega=g_1\,\dd x+g_2\,\dd y
\in A\,\dd x\oplus A\,\dd y,
$
where
$$
g_1=\sum_{0\leq i,j<p}a_{ij}x^iy^j,
\qquad
g_2=\sum_{0\leq i,j<p}b_{ij}x^iy^j.
$$
Its specializations parametrize all elements of $L^*$. Under the introduced pairing, the coordinate functions $a_{ij},b_{ij}$ are identified, respectively, with the elements
$$
x^{p-1-i}y^{p-1-j}\px,
\qquad
x^{p-1-i}y^{p-1-j}\py
$$
of the algebra $L$. Thus,
$
R=\kk[L^*]\simeq S(L).
$
We shall use this identification throughout.

The derivations $\px,\py$ and the functional $\kap$ are extended to $A$ $R$-linearly; in particular, $\kap:A\to R$. Every $D\in L$ is also regarded as an $R$-linear derivation of $A$.

We record the properties of the functional $\kap$ that will be used to transfer derivations between factors.

\begin{lemma}
\label{l-kappa}
For arbitrary $H,H_1,H_2\in A$, the following statements hold:
\begin{enumerate}[label={\rm (}\roman*\rm{)}]
\item
$
\kap(\px H)=\kap(\py H)=0.
$
\item
For $\partial_i\in\{\px,\py\}$, we have
$
\kap\bigl((\partial_iH_1)H_2\bigr)
=
-\kap\bigl(H_1\partial_iH_2\bigr).
$
\item
For an $R$-linear derivation
$
U=u_1\px+u_2\py,\qquad u_1,u_2\in A,
$
we have
$$
\kap\bigl(U(H)+(\diver U)H\bigr)=0,
\qquad
\diver U=\px u_1+\py u_2.
$$
\end{enumerate}
\end{lemma}

\begin{proof}
A derivative with respect to $x$ or $y$ does not contain the monomial $x^{p-1}y^{p-1}$, which proves $(i)$. Formula $(ii)$ follows by applying $(i)$ to $H_1H_2$ and using the Leibniz rule. Finally,
$$
U(H)+(\diver U)H
=
\px(u_1H)+\py(u_2H),
$$
and hence $(iii)$ follows from $(i)$.
\end{proof}

These identities remain valid after localizations of the coefficient ring $R$ that will be used below. In this case, $\px,\py$ and $\kap$ are extended linearly over the corresponding localized ring.

\subsection{First variation operators and the invariance criterion}

For a fixed $D=f_1\px+f_2\py\in L$, define a derivation $X_D$ of the algebra $R$ as the first variation operator along $D\circ\omega$:
$$
F(\omega+\varepsilon(D\circ\omega))
=
F(\omega)+\varepsilon X_D(F)(\omega),
\qquad F\in R,\quad \varepsilon^2=0.
$$
Extend $X_D$ to $A$ by setting $X_D(x)=X_D(y)=0$. From the definition of the action $\circ$, we obtain
\begin{align}
X_D(g_1)
&=
D(g_1)+hg_1+g_1\px f_1+g_2\px f_2,
\label{eq:XD-g1}\\
X_D(g_2)
&=
D(g_2)+hg_2+g_1\py f_1+g_2\py f_2,
\label{eq:XD-g2}
\end{align}
where $h=\diver D$. Since $X_D$ acts only on the coefficients, whereas $\px,\py$ act only on the variables $x,y$, we have
$
[X_D,\px]=[X_D,\py]=0.
$
Moreover, extraction of the coefficient of $x^{p-1}y^{p-1}$ commutes with the action of $X_D$:
\begin{equation}
\label{XD-kappa}
X_D(\kap(H))=\kap(X_D(H)),
\qquad H\in A.
\end{equation}

The next lemma clarifies the relation between the first variation and the natural action of $L$ on $S(L)$ and gives an invariance criterion for expressions of the form $\kap(H)$.

\begin{lemma}
\label{invariance-criterion}
The following statements hold:
\begin{enumerate}[label={\rm (}\roman*\rm{)}]
\item
For every $F\in R$
$$
F\in S(L)^L
\quad\Longleftrightarrow\quad
X_D(F)=0
\text{ for all }D\in L.
$$
\item
For every $H\in A$
$$
\kap(H)\in S(L)^L
\quad\Longleftrightarrow\quad
\kap(X_D(H))=0
\text{ for all }D\in L.
$$
\end{enumerate}
\end{lemma}

\begin{proof}
We show that the natural action of $D$ on $R\simeq S(L)$ is given by the operator $-X_D$. For $E\in L$, consider the linear function
$
\ell_E(\omega)=\langle\omega,E\rangle.
$
By the definition of the first variation and the property of the coadjoint action,
$$
X_D(\ell_E)(\omega)
=
\langle D\circ\omega,E\rangle
=
-\langle\omega,[D,E]\rangle
=
-\ell_{[D,E]}(\omega).
$$
At the same time, the natural action of $D$ on $S(L)$ is defined on generators by the formula $D\cdot E=[D,E]$, and therefore, after identification with $R$, we have
$
D\cdot\ell_E=\ell_{[D,E]}.
$
The linear functions $\ell_E$ generate $R$ as an algebra, and both operators are derivations. Hence,
$$
D\cdot F=-X_D(F),
\qquad F\in R,
$$
which proves $(i)$. Statement $(ii)$ follows from $(i)$ and equality \eqref{XD-kappa}.
\end{proof}

Note that every $F\in R$ admits the representation
$
F=\kap\bigl(Fx^{p-1}y^{p-1}\bigr).
$
Thus, the formulation of the criterion in terms of $\kap$ does not restrict the class of polynomials to which it can be applied.

The natural action of $L$ on $S(L)$ is restricted. Since it is given by the operators $-X_D$ and $p$ is odd, from the equality $(-X_D)^p=-X_{D^{[p]}}$ we obtain
$
X_{D^{[p]}}=X_D^p,
\qquad D\in L.
$
This equality also holds for the extensions of these operators to $A$.

For an $R$-linear derivation
$
U=u_1\px+u_2\py, u_1,u_2\in A
$
set
$$
X_D(U)=[X_D,U]
=X_D(u_1)\px+X_D(u_2)\py.
$$
In particular, for
$
Y=g_2\px-g_1\py
$
it follows from \eqref{eq:XD-g1}, \eqref{eq:XD-g2}, and the commutator formula \eqref{bracket} that
\begin{equation}
\label{variation-Y}
X_D(Y)=[D,Y]+2(\diver D)Y.
\end{equation}
On compositions of such operators, the action of $X_D$ is also defined by the commutator; it satisfies the rule
$$
X_D(UV)=X_D(U)V+UX_D(V).
$$


\section{Construction of two symmetric invariants}
\label{sec:construction}

Set
$$
Y=g_2\px-g_1\py,
\qquad
c=\diver Y=\px g_2-\py g_1.
$$
Introduce the differential polynomial
\begin{equation}
\label{Omega}
\Omega_p
=
\sum_{r=0}^{p-2}
(-1)^rY^{p-2-r}(g_1)\,Y^r(g_2)
\in A
\end{equation}
and define two polynomial functions on $L^*$:
$$
I_1=\kap(c\Omega_p),
\qquad
I_2=\kap(\Omega_p^{p-1}).
$$

Endow $R$ with the grading by coefficients in which all $a_{ij},b_{ij}$ have degree $1$. Extend it to $A$ by assigning degree $0$ to $x,y$, and set $A_d=R_d\otimes_{\kk}O_2$. The operator $Y$ increases the degree in the coefficients by $1$, while the functional $\kap$ preserves this grading. Therefore,
$$
\Omega_p\in A_p,
\qquad
I_1\in R_{p+1},
\qquad
I_2\in R_{p(p-1)}.
$$
Below we prove the invariance and nonvanishing of $I_1,I_2$, as well as the independence of their differentials.

\subsection{Small characteristics}

For $p=3$, formula \eqref{Omega} takes the form
$$
\Omega_3
=
Y(g_1)g_2-g_1Y(g_2)
=
\Delta,
$$
where
\begin{equation}
\label{Delta}
\Delta
=
g_1^2\py g_2
+
g_2^2\px g_1
-
g_1g_2(\px g_2+\py g_1).
\end{equation}
Hence,
$$
I_1=\kap\bigl((\px g_2-\py g_1)\Delta\bigr),
\qquad
I_2=\kap(\Delta^2),
$$
and these functions belong to the homogeneous components of degrees $4$ and $6$, respectively. The invariant $I_1$ in characteristic $3$ was found by the author in \cite{Bedratyuk2011}.

\medskip

For comparison, we also temporarily consider characteristic $p=2$, using the same definitions over a field of this characteristic. Then
$$
\Omega_2=g_1g_2,
\qquad
c=\px g_2+\py g_1.
$$
Denote the corresponding functions by
$$
F_2=\kap(g_1g_2),
\qquad
F_3=\kap(g_1g_2c),
$$
where the subscripts indicate their degrees. We verify their invariance directly. For $D=f\px$, $f\in O_2$, in characteristic $2$ the first variation formulas give
$$
X_D(g_1g_2)
=
\px(fg_1g_2)+\py(g_1^2f)
$$
and
$$
\begin{aligned}
X_D(g_1g_2c)
={}&
\px(fg_1g_2c)
+\px(g_1^2g_2\py f)
+\py(g_1^2f\py g_1).
\end{aligned}
$$
Here we used the equalities
$
\partial_i(g_1^2)=0,
\px^2=\py^2=0.
$
After applying $\kap$, the right-hand sides vanish. The case $D=f\py$ is obtained by interchanging $x\leftrightarrow y$, $g_1\leftrightarrow g_2$. Since such derivations span $L$ as a vector space, the functions $F_2,F_3$ are invariant.

In coordinates, these invariants have the form
\begin{align*}
F_2={}&
a_{00}b_{11}
+a_{01}b_{10}
+a_{10}b_{01}
+a_{11}b_{00},
\\
F_3={}&
a_{00}a_{01}b_{11}
+a_{00}a_{11}b_{01}
+a_{01}^{2}b_{10}
+a_{01}a_{10}b_{01}
+
a_{01}b_{10}^{2}
+a_{10}b_{00}b_{11}
+a_{10}b_{01}b_{10}
+a_{11}b_{00}b_{10}.
\end{align*}
Thus, the construction via $\Omega_p$ also gives invariants for $p=2$. This case is included only for comparison; from now on we again assume $p>2$.

\subsection{The first invariant and the restricted $p$-th power}

To prove the invariance of $I_1$, we relate its explicit formula to the $p$-fold composition of the derivation $Y$. Although the coefficients of $Y$ are universal, in characteristic $p$ the operator $Y^p$ is also an $R$-linear derivation of the algebra $A$.

\begin{lemma}
The identity
$$
I_1=\kap\bigl(\omega(Y^p)\bigr)
$$
holds, where $Y^p$ denotes the $p$-fold composition of $Y$ as an operator on $A$.
\end{lemma}

\begin{proof}
Applying $Y$ to \eqref{Omega} and using the Leibniz rule, we obtain a telescoping sum. After cancellation of the intermediate terms, we are left with
$$
Y(\Omega_p)
=
Y^{p-1}(g_1)g_2-g_1Y^{p-1}(g_2).
$$
Since
$
Y(x)=g_2,
Y(y)=-g_1,
$
we have
$$
Y^p(x)=Y^{p-1}(g_2),
\qquad
Y^p(y)=-Y^{p-1}(g_1).
$$
Therefore,
$$
\omega(Y^p)
=
g_1Y^{p-1}(g_2)-g_2Y^{p-1}(g_1),
$$
and hence
$$
Y(\Omega_p)=-\omega(Y^p).
$$
Applying part $(iii)$ of Lemma~\ref{l-kappa} to $U=Y$ and $H=\Omega_p$, we obtain
$
\kap\bigl(Y(\Omega_p)+c\Omega_p\bigr)=0.
$
Thus,
$$
I_1=\kap(c\Omega_p)
=\kap\bigl(\omega(Y^p)\bigr).
$$
\end{proof}

This representation allows us to prove the invariance of $I_1$ without expanding its coordinate expression.

\begin{theorem}
\label{I1-invariant}
The function $I_1$ is a symmetric invariant:
$
I_1\in R^L.
$
\end{theorem}

\begin{proof}
Let $D\in L$ and $h=\diver D$. By \eqref{variation-Y},
$$
X_D(Y)=[D,Y]+2hY.
$$
The action of $X_D$ on compositions of operators satisfies the Leibniz rule. Hence,
$$
X_D(Y^p)
=
[D,Y^p]
+
2\sum_{j=0}^{p-1}Y^j(hY)Y^{p-1-j}.
$$
Here $hY$ denotes the composition of the operator of multiplication by $h$ with the derivation $Y$. In the associative algebra $\operatorname{End}_R(A)$, we have
$$
(\ad Y)^{p-1}(hY)
=
\sum_{j=0}^{p-1}
(-1)^j\binom{p-1}{j}Y^{p-1-j}(hY)Y^j.
$$
Since $\binom{p-1}{j}\equiv(-1)^j\pmod p$, after changing the index we obtain
$$
\sum_{j=0}^{p-1}Y^j(hY)Y^{p-1-j}
=
(\ad Y)^{p-1}(hY).
$$
Next, from the equality
$
[Y,hY]=Y(h)Y
$
it follows by induction that
$$
(\ad Y)^{p-1}(hY)=Y^{p-1}(h)Y.
$$
Thus,
\begin{equation}
\label{variation-Yp}
X_D(Y^p)
=
[D,Y^p]+2Y^{p-1}(h)Y.
\end{equation}

Set $H=\omega(Y^p)$. By the Leibniz rule,
$$
X_D(H)
=
(D\circ\omega)(Y^p)+\omega(X_D(Y^p)).
$$
Taking into account
$$
(\mathcal L_D\omega)(Y^p)
=
D\bigl(\omega(Y^p)\bigr)-\omega([D,Y^p])
$$
and \eqref{variation-Yp}, we obtain
$$
X_D(H)
=
D(H)+hH+2Y^{p-1}(h)\omega(Y).
$$
The last term is zero, since
$
\omega(Y)=g_1g_2-g_2g_1=0.
$
Hence, $X_D(H)=D(H)+hH$. Now, by \eqref{XD-kappa} and part $(iii)$ of Lemma~\ref{l-kappa}, we have
$$
X_D(I_1)
=
\kap(X_D(H))
=
\kap(D(H)+hH)
=0.
$$
By Lemma~\ref{invariance-criterion}, this proves the invariance of $I_1$.
\end{proof}

Thus, the invariance of $I_1$ follows from its representation in terms of $Y^p$, the first variation formula for this operator, and the equality $\omega(Y)=0$.



\section{Local normalization and the second symmetric invariant}
\label{sec:second-invariant}

To prove the invariance of $I_2$, we use a local normalization of the derivation $Y$. It simplifies the expression $\Omega_p$ and allows us to reduce the computation of its variation to an operator-transfer identity under the functional $\kap$.

\subsection{Universal normalization identity}

The passage from $Y$ to the normalized derivation $Z=g_1^{-1}Y$ is based on the following general identity.

\begin{lemma}
\label{universal-normalization}
Let $C$ be a commutative $\kk$-algebra, $T$ a derivation of $C$, $a\in C^\times$, and $b\in C$. Then
$$
a^p(a^{-1}T)^{p-2}\left(\frac ba\right)
=
\sum_{r=0}^{p-2}
(-1)^rT^r(a)\,T^{p-2-r}(b).
$$
\end{lemma}

\begin{proof}
Consider the truncated series
$$
\alpha(t)=\sum_{j=0}^{p-2}\frac{T^j(a)}{j!}t^j,
\qquad
\beta(t)=\sum_{j=0}^{p-2}\frac{T^j(b)}{j!}t^j
$$
and the polynomial
$$
s(t)=\sum_{j=0}^{p-2}
\frac{T^j(a)}{(j+1)!}t^{j+1}.
$$
All denominators are invertible in $\kk$. Since $s(t)=at+O(t^2)$ and $a$ is invertible, there exists an inverse formal series $t=t(s)\in C[[s]]$. Moreover, $s'(t)=\alpha(t)$, hence
$$
\frac{\dd}{\dd s}
=
\alpha(t)^{-1}\frac{\dd}{\dd t}.
$$

To explain the passage to iterations of $a^{-1}T$, set
$$
\mathcal T(u)=
\sum_{j=0}^{p-2}\frac{T^j(u)}{j!}t^j,
\qquad u\in C.
$$
By the Leibniz rule,
$$
\mathcal T(uv)\equiv\mathcal T(u)\mathcal T(v)
\pmod{t^{p-1}},
\qquad
\frac{\dd}{\dd t}\mathcal T(u)
\equiv\mathcal T(T(u))\pmod{t^{p-2}}.
$$
The first equality also gives $\mathcal T(a^{-1})\equiv\alpha(t)^{-1}\pmod{t^{p-1}}$. Applying these relations successively, for $0\leq m\leq p-2$ we obtain
$$
\left(\alpha(t)^{-1}\frac{\dd}{\dd t}\right)^m
\frac{\beta(t)}{\alpha(t)}
\equiv
\mathcal T\left((a^{-1}T)^m\left(\frac ba\right)\right)
\pmod{t^{p-1-m}}.
$$
Hence, after changing variables and substituting $s=0$,
$$
\left.
\left(\frac{\dd}{\dd s}\right)^m
\frac{\beta(t(s))}{\alpha(t(s))}
\right|_{s=0}
=
(a^{-1}T)^m\left(\frac ba\right),
\qquad 0\leq m\leq p-2.
$$
In particular,
$$
\frac{1}{(p-2)!}
(a^{-1}T)^{p-2}\left(\frac ba\right)
=
[s^{p-2}]
\frac{\beta(t(s))}{\alpha(t(s))}.
$$

For a formal differential $F(t)\,\dd t$, denote by $\Res_{t=0}$ the coefficient of $t^{-1}$ in $F(t)$. By the change-of-variables formula for the formal residue and the equality $\dd s=\alpha(t)\,\dd t$, we have
\begin{align*}
\relax [s^{p-2}]
\frac{\beta(t(s))}{\alpha(t(s))}
&=
\Res_{s=0}
\frac{\beta(t(s))}{\alpha(t(s))}
s^{-(p-1)}\,\dd s=
\Res_{t=0}
\beta(t)s(t)^{-(p-1)}\,\dd t.
\end{align*}
In characteristic $p$, $s(t)^p=a^pt^p+O(t^{2p})$, and therefore
$$
s(t)^{-(p-1)}
=\frac{s(t)}{s(t)^p}
=a^{-p}t^{-p}s(t)+O(t).
$$
Hence
$$
\Res_{t=0}\beta(t)s(t)^{-(p-1)}\,\dd t
=
a^{-p}[t^{p-1}]\bigl(\beta(t)s(t)\bigr).
$$
Thus,
$$
\begin{aligned}
a^p(a^{-1}T)^{p-2}\left(\frac ba\right)
&=
(p-2)!
\sum_{r=0}^{p-2}
\frac{T^r(a)T^{p-2-r}(b)}
{(r+1)!(p-2-r)!}\\
&=
\sum_{r=0}^{p-2}
(-1)^rT^r(a)\,T^{p-2-r}(b).
\end{aligned}
$$
\end{proof}

\subsection{Normalized derivation}

Set
$$
R_1=R[a_{00}^{-1}],
\qquad
A_1=R_1\otimes_{\kk}O_2.
$$
Thus, we localize the coefficient ring at the element $a_{00}$. By the Frobenius formula and the relations $x^p=y^p=0$, we have
$
g_1^p=a_{00}^p.
$
Therefore, $g_1$ is invertible in $A_1$, with
$
g_1^{-1}=a_{00}^{-p}g_1^{p-1}.
$
This localization corresponds to the open subset
$$
U_1=\{\omega\in L^*\mid a_{00}(\omega)\neq0\}, \quad a_{00}(\omega)
=
\left\langle
\omega,x^{p-1}y^{p-1}\px
\right\rangle.
$$

Every derivation $X_D$ extends uniquely to $R_1$ by the rule
$$
X_D(a_{00}^{-1})
=-a_{00}^{-2}X_D(a_{00}),
$$
and then to $A_1$ subject to $X_D(x)=X_D(y)=0$. The commutation with $\px,\py$ and equality \eqref{XD-kappa} remain valid.

In $A_1$, define
$$
w=\frac{g_2}{g_1},
\qquad
Z=g_1^{-1}Y=w\px-\py,
$$
and also
$$
\psi=Z^{p-2}(w),
\qquad
\chi=Z^{p-1}(w),
\qquad
\rho=\diver Z=\px w.
$$

The next two lemmas contain technical identities that will be used in the proof of the invariance of $I_2$.

\begin{lemma} \label{lem:local-identities} The following identities hold:
\begin{enumerate}[label={\rm (}\roman*\rm{)}]
    \item $\Omega_p=-g_1^p\psi,$ \hfill \refstepcounter{equation}\label{Omega-normalized}{\rm (\theequation)}
    \item $Z^p=\chi\px,$ \hfill \refstepcounter{equation}\label{Zp}{\rm (\theequation)}
    \item $Z(\chi)=\rho\chi.$ \hfill \refstepcounter{equation}\label{Zchi}{\rm (\theequation)}
\end{enumerate}
\end{lemma}

\begin{proof}
$(i)$ Apply Lemma \ref{universal-normalization} to
$$
T=Y,\qquad a=g_1,\qquad b=g_2.
$$
We obtain
$$
g_1^pZ^{p-2}(w)
=
\sum_{r=0}^{p-2}
(-1)^rY^r(g_1)Y^{p-2-r}(g_2).
$$
After replacing $r\mapsto p-2-r$ and taking into account that $p-2$ is odd, the right-hand side is equal to $-\Omega_p$. This proves $(i)$.

$(ii)$ The operator $Z^p$ is an $R_1$-linear derivation. Since
$
Z(x)=w, Z(y)=-1,
$
we have
$$
Z^p(x)=Z^{p-1}(w)=\chi,
\qquad
Z^p(y)=0.
$$
A derivation of $A_1$ is determined by its values on $x,y$, so $(ii)$ is proved.

$(iii)$ Finally, $[Z,Z^p]=0$, whence
$$
0=[Z,\chi\px]
=
\bigl(Z(\chi)-\chi\px w\bigr)\px.
$$
Applying this operator to $x$, we obtain
$
Z(\chi)=\rho\chi.
$
\end{proof}

\begin{lemma}
\label{lem:variation-Z}
Let
$$
D=f\px,\qquad f\in O_2,\qquad h=\px f.
$$
Then
\begin{enumerate}[label={\rm (}\roman*\rm{)}]
    \item $X_D(w)=D(w)-Z(f),$ \hfill \refstepcounter{equation}\label{eq:variation-w}{\rm (\theequation)}
    
    \item $X_D(Z)=[D,Z],$ \hfill \refstepcounter{equation}\label{eq:variation-Z}{\rm (\theequation)}
    
    \item $X_D(Z^m)=[D,Z^m],\qquad m\geq1.$ \hfill \refstepcounter{equation}\label{eq:variation-Zm}{\rm (\theequation)}
\end{enumerate}
\end{lemma}

\begin{proof}
$(i)$ By \eqref{eq:XD-g1}, \eqref{eq:XD-g2},
$$
X_D(g_1)=D(g_1)+2hg_1, \quad 
X_D(g_2)=D(g_2)+hg_2+(\py f)g_1.
$$
Since $w=g_2/g_1$, we have
\begin{gather*}
X_D(w)
=
\frac{X_D(g_2)g_1-g_2X_D(g_1)}{g_1^2}
=
\frac{
D(g_2)g_1-g_2D(g_1)
}{g_1^2}
-h\frac{g_2}{g_1}
+\py f
=\\=
D\left(\frac{g_2}{g_1}\right)-hw+\py f
=
D(w)-hw+\py f.
\end{gather*}
Since
$
Z(f)=wh-\py f,
$
we obtain
$
X_D(w)=D(w)-Z(f).
$

\medskip 

$(ii)$ Using \eqref{variation-Y} and \eqref{eq:XD-g1}, we have
$$
\begin{aligned}
X_D(Z)
&=
X_D(g_1^{-1})Y+g_1^{-1}X_D(Y)=
-g_1^{-2}X_D(g_1)Y
+g_1^{-1}\bigl([D,Y]+2hY\bigr)=\\
&=
-g_1^{-2}D(g_1)Y
+g_1^{-1}[D,Y].
\end{aligned}
$$
On the other hand,
$$
[D,Z]
=
[D,g_1^{-1}Y]
=
D(g_1^{-1})Y+g_1^{-1}[D,Y], \quad 
D(g_1^{-1})=-g_1^{-2}D(g_1).
$$
Hence,
$
X_D(Z)=[D,Z].
$

$(iii)$ Equality \eqref{eq:variation-Zm} follows from \eqref{eq:variation-Z} by the Leibniz rule for compositions of operators.
\end{proof}

Thus, the preceding lemma allows us to compute variations of expressions constructed using iterations of the normalized derivation $Z$. To prove the invariance of $I_2$, we need one more identity that allows us to transform the term containing $Z^{p-1}(f)$.

\subsection{Auxiliary operator-transfer identity}

When computing the variation $X_D(I_2)$, the expression
$
\kap\bigl(\psi^{p-2}Z^{p-1}(f)\bigr)
$
will arise. The next lemma allows us to replace it by an expression containing only $\partial_x f=\operatorname{div}(f\partial_x)$, and thus to reduce the subsequent proof to identity $(iii)$ of Lemma~\ref{l-kappa}.

\begin{lemma}
\label{lem:integration-identity}
For every $f\in A_1$, we have
\begin{equation} \label{eq:integration-identity}
\kap\bigl(\psi^{p-2}Z^{p-1}(f)\bigr)
=
\kap\bigl((\px f)\psi^{p-1}\bigr).
\end{equation}
\end{lemma}

\begin{proof}
From part $(iii)$ of Lemma~\ref{l-kappa}, we obtain
\begin{equation}
\label{Z-adjoint}
\kap\bigl((Z+\rho)(a)b\bigr)
=
-\kap\bigl(aZ(b)\bigr),
\qquad a,b\in A_1.
\end{equation}

Here $Z+\rho$ denotes the sum of the operator $Z$ and the operator of multiplication by $\rho$. First, we justify the localization in which division by $\chi$ is possible. Denote
$$
q=\chi(0,0)\in R_1.
$$
The element $q$ is nonzero. Indeed, specialize
$
g_1=1, g_2=1+x^{p-1}.
$
Then
$$
w=1+x^{p-1},
\qquad
Z=(1+x^{p-1})\px-\py.
$$
The leading coefficient of $Z^{p-1}(w)$ is produced only by applying $\px$ to $x^{p-1}$ exactly $p-1$ times, and it is equal to
$
(p-1)!=-1.
$
Hence $q\neq0$ in $R_1$.

Pass to the localization
$
R_{1,q}=R_1[q^{-1}],
A_{1,q}=R_{1,q}\otimes_{\kk}O_2.
$
By the Frobenius formula,
$
\chi^p=q^p,
$
and therefore in $A_{1,q}$
$
\chi^{-1}=q^{-p}\chi^{p-1}.
$

From \eqref{Zchi}, we obtain the operator identity
$
Z+\rho=\chi^{-1}Z\chi.
$
Successively using \eqref{Z-adjoint} and the fact that $p-1$ is even, we get
$$
\kap\bigl(\psi^{p-2}Z^{p-1}(f)\bigr)
=
\kap\bigl(f(Z+\rho)^{p-1}(\psi^{p-2})\bigr).
$$
Since
$
Z(\psi)=\chi,
$
we have
$
Z(\psi^{p-1})
=
(p-1)\psi^{p-2}\chi
=
-\chi\psi^{p-2}.
$
Therefore,
$$
\begin{aligned}
(Z+\rho)^{p-1}(\psi^{p-2})
&=
\chi^{-1}Z^{p-1}(\chi\psi^{p-2})
=
-\chi^{-1}Z^p(\psi^{p-1})
=
-\px(\psi^{p-1}),
\end{aligned}
$$
where \eqref{Zp} is used in the last equality. Hence
$$
\begin{aligned}
\kap\bigl(\psi^{p-2}Z^{p-1}(f)\bigr)
&=
-\kap\bigl(f\px(\psi^{p-1})\bigr)\\
&=
\kap\bigl((\px f)\psi^{p-1}\bigr).
\end{aligned}
$$
Both sides of \eqref{eq:integration-identity} belong to $R_1$. Since $R_1$ is an integral domain and $q\neq0$, the map $R_1\to R_{1,q}$ is injective. Therefore, the proved equality already holds in $R_1$, without assuming the invertibility of $\chi$ in $A_1$.
\end{proof}

Thus, the operator-transfer identity allows us to replace the expression involving $Z^{p-1}(f)$ by an expression containing only $\px f$.

\subsection{Invariance of the second invariant}

We use the formulas obtained above for the variations of $w$, $Z$, and $\psi$, together with the operator-transfer identity, to verify the invariance criterion for $I_2$.

\begin{theorem}
\label{I2-invariant}
The function $I_2$ is a symmetric invariant:
$
I_2\in R^L.
$
\end{theorem}

\begin{proof}
First, let
$
D=f\px, f\in O_2.
$
We work in the localization $A_1$. By \eqref{Omega-normalized},
$$
I_2
=
\kap(\Omega_p^{p-1})
=
a_{00}^{p(p-1)}\kap(\psi^{p-1}),
$$
since $p-1$ is even and $g_1^p=a_{00}^p$. The factor $a_{00}^{p(p-1)}$ is a $p$-th power and is therefore annihilated by $X_D$. By Lemma \ref{lem:variation-Z},
\begin{gather*}
X_D(\psi)
=
X_D\bigl(Z^{p-2}(w)\bigr)=
[D,Z^{p-2}](w)+Z^{p-2}(X_D(w))= \\
D(\psi)-Z^{p-2}(D(w))
+Z^{p-2}(D(w)-Z(f))=
D(\psi)-Z^{p-1}(f).
\end{gather*}
Hence
$$
X_D(\psi^{p-1})
=
D(\psi^{p-1})
+
\psi^{p-2}Z^{p-1}(f).
$$
Using Lemma \ref{lem:integration-identity}, we obtain
$$
\begin{aligned}
\kap\bigl(X_D(\psi^{p-1})\bigr)
&=
\kap\bigl(D(\psi^{p-1})\bigr)
+
\kap\bigl((\px f)\psi^{p-1}\bigr)\\
&=
\kap\bigl(\px(f\psi^{p-1})\bigr)
=
0.
\end{aligned}
$$
Hence $X_D(I_2)=0$ in $R_1$. But $X_D(I_2)\in R$, and the map $R\to R_1$ is injective. Therefore, $X_D(I_2)=0$ already in $R$.

Now consider the simultaneous interchange
$
x\leftrightarrow y,
g_1\leftrightarrow g_2.
$
On the coefficients, it is given by the rule
$
a_{ij}\leftrightarrow b_{ji}.
$
This interchange sends $Y$ to $-Y$. Replacing the index $r\mapsto p-2-r$ in \eqref{Omega} shows that $\Omega_p$ is unchanged. The functional $\kap$ is also compatible with this interchange.

Hence the equality obtained for all $D=f\px$ is transformed into the corresponding equality for all $D=f\py$. By linearity, it holds for every $D\in L$. Criterion $(i)$ of Lemma~\ref{invariance-criterion} completes the proof.
\end{proof}

\subsection{Independence of the differentials}

After establishing the invariance of $I_1,I_2$, we prove that their differentials are linearly independent over the fraction field $\Frac R$. For this purpose, we restrict the invariants to an explicit two-parameter family of forms.

\begin{theorem}
\label{independence}
The differentials of the invariants $I_1,I_2$ are linearly independent over $\Frac R$:
$$
\dd I_1\wedge\dd I_2\neq0.
$$
In particular, $I_1,I_2$ are algebraically independent over $\kk$, nonzero, and have degrees
$$
\deg_R I_1=p+1,
\qquad
\deg_R I_2=p(p-1).
$$
\end{theorem}

\begin{proof}
Consider the two-parameter family
$$
\omega_{a,b}
=
\dd x+
\left(
axy^{p-1}+bx^{p-1}y^{p-2}
\right)\dd y,
\qquad a,b\in\kk.
$$
Here
$
g_1=1,
g_2=axy^{p-1}+bx^{p-1}y^{p-2},
Z=g_2\px-\py.
$
For $0\leq j\leq p-3$, we have
\begin{equation}
\label{slice-vanishing}
g_2\px(\py^jg_2)=0
\end{equation}
in $O_2$. Indeed, products of two terms containing the parameter $a$ have degree in $y$ at least $2p-2-j$. Mixed products have degree in $y$ at least $2p-3-j$. For the indicated values of $j$, these degrees are at least $p$. The product of two terms containing $b$ has degree in $x$ equal to $2p-3\geq p$. All these products vanish in $O_2$.

It follows from \eqref{slice-vanishing} by induction that
$$
Z^{p-2}(g_2)=(-\py)^{p-2}(g_2).
$$
Taking into account
$
(p-1)!=-1,
$
$
(p-2)!=1,
$
we obtain
$
Z^{p-2}(g_2)=axy-bx^{p-1}.
$
From \eqref{Omega-normalized}, it follows that
$
\Omega_p=-axy+bx^{p-1}.
$
Moreover,
$
c=\px g_2
=
ay^{p-1}-bx^{p-2}y^{p-2}.
$
Therefore,
\begin{equation}
\label{I1-slice}
I_1(\omega_{a,b})=2ab.
\end{equation}

For the second invariant, we have
$$
I_2(\omega_{a,b})
=
\kap\bigl((-axy+bx^{p-1})^{p-1}\bigr).
$$
Every term containing at least one factor $bx^{p-1}$ has degree in $x$ at least
$$
(p-2)+(p-1)=2p-3\geq p
$$
and is therefore zero. Hence
\begin{equation}
\label{I2-slice}
I_2(\omega_{a,b})=a^{p-1}.
\end{equation}

The restriction of the map $(I_1,I_2)$ to this family has the form
$
(a,b)\longmapsto(2ab,a^{p-1}).
$
Its Jacobian form is equal to
$$
d(2ab)\wedge d(a^{p-1})
=
2a^{p-1}\,\dd a\wedge\dd b.
$$
It is nonzero for $a\neq0$. Therefore, $dI_1\wedge dI_2\neq0$ on a nonempty open subset of $L^*$. Algebraic independence also follows directly from \eqref{I1-slice}, \eqref{I2-slice}: the image of this family contains the open subset
$
\{(u,v)\in\kk^2\mid v\neq0\}.
$
Finally,
$
I_1(\omega_{1,1})=2\neq0,
I_2(\omega_{1,1})=1,
$
so both invariants are nonzero and have the stated degrees.
\end{proof}

The expanded coordinate expressions of these invariants are cumbersome. After collecting like terms, $I_1$ contains $118$ terms for $p=3$ and $14\,304$ terms for $p=5$. For $p=3$, the invariant $I_2$ contains $248$ terms, while for $p=5$ already the expression $\Omega_5$ in the algebra $A$ contains $17\,554$ terms. This explains the usefulness of compact operator formulas instead of a full coordinate expansion.


\section{Regular coadjoint forms}
\label{sec:regular-forms}

The explicit construction of the invariants $I_1$ and $I_2$ does not yet prove that they generate the entire algebra $S(L)^L$ over $S(L)^p$: for this, geometric information about the coadjoint representation is also needed. In this section, we study the stabilizers of coadjoint forms, directly establish the equality $\ind W_2=2$, and construct a two-dimensional linear family of forms, every nonzero element of which is regular. This construction will allow us to prove that the set of nonregular forms has codimension at least two and will provide the geometric basis for the subsequent application of the generation criterion.

\subsection{Stabilizers and the index}

For $\xi\in L^*$, define the skew-symmetric bilinear form
$
B_\xi(D,E)=\xi([D,E]).
$
Its kernel coincides with the stabilizer of the coadjoint action:
$$
L_\xi
=
\{D\in L\mid D\circ\xi=0\}
=
\ker B_\xi.
$$
The index of the Lie algebra is defined by
$
\ind L=\min_{\xi\in L^*}\dim L_\xi.
$
A form $\xi$ is called \textit{regular} if $\dim L_\xi=\ind L$. Denote by $T_\xi L^*$ the tangent space to $L^*$ at the point $\xi$, and by $T_\xi^*L^*$ the corresponding cotangent space. Since $L^*$ is a vector space, we have canonical identifications
$$
T_\xi L^*\simeq L^*,
\qquad
T_\xi^*L^*\simeq (L^*)^*\simeq L.
$$
Therefore, the differential of a function $F\in R$ at a point $\xi$ can be regarded as an element $\dd_\xi F\in L$. If $F\in R^L$, then by the invariance criterion, for every $D\in L$ we have
$$
0
=X_D(F)(\xi)
=\dd_\xi F(D\circ\xi)
=-\xi([D,\dd_\xi F]).
$$
The sign here corresponds to the coadjoint action fixed in Section~\ref{sec:preliminaries}. Therefore,
$
\xi([D,d_\xi F])=0
$
for all $D\in L,$ and this means that
$
d_\xi F\in L_\xi.
$

\subsection{A two-dimensional family of regular coadjoint forms}

To estimate the codimension of the set of nonregular forms, we construct a two-dimensional linear subspace of $L^*$, every nonzero element of which is a regular coadjoint form, that is, has a stabilizer of the minimal dimension $2$.

\begin{lemma}
\label{regular-plane}
For every pair $(a,b)\neq(0,0)$, the form
$$
\eta_{a,b}
=
\left(b+ax^{p-1}y\right)\dd x
+
\left(a+bx\right)\dd y
$$
has a two-dimensional stabilizer.
\end{lemma}

\begin{proof}
Since multiplication of a form by a nonzero scalar does not change its stabilizer, we consider two cases.

\textit{Case $a=0$.}
Here $b\neq0$, so we may assume $b=1$. We have
$$
\eta_{0,1}=\dd x+x\dd y.
$$
For $D=f_1\px+f_2\py$, we obtain
\begin{align*}
D\circ\eta_{0,1}
&=
\dd f_1+f_1\dd y+x\dd f_2
+(\px f_1+\py f_2)(\dd x+x\dd y)=
\left(2\px f_1+x\px f_2+\py f_2\right)\dd x\\
&\quad+
\left(f_1+\py f_1+x\px f_1+2x\py f_2\right)\dd y.
\end{align*}
Thus, the stabilizer equation is equivalent to the system
\begin{equation}
\label{eq:stabilizer-first-point}
\begin{cases}
2\px f_1+x\px f_2+\py f_2=0,\\
f_1+\py f_1+x\px f_1+2x\py f_2=0.
\end{cases}
\end{equation}
Write
$$
f_1=\sum_{i=0}^{p-1}A_i x^i,
\qquad
f_2=\sum_{i=0}^{p-1}B_i x^i,
\qquad
A_i,B_i\in\kk[y]/(y^p).
$$
Equating the coefficients of $x^i$, for $0\leq i\leq p-1$ we obtain
\begin{align}
2(i+1)A_{i+1}+(\py+i)B_i&=0,
\label{eq:first-point-rec1}\\
(\py+i+1)A_i+2\py B_{i-1}&=0,
\label{eq:first-point-rec2}
\end{align}
where $A_p=0$ and $B_{-1}=0$.

The boundary equations have the form
$$
(\py-1)B_{p-1}=0,
\qquad
(\py+1)A_0=0.
$$
Since $\py^p=0$, the operator $\py-\lambda$ is invertible for every $\lambda\in\kk^\times$. Therefore, $B_{p-1}=0$ and $A_0=0$. For $0\leq i\leq p-2$, from \eqref{eq:first-point-rec1} we have
$$
A_{i+1}
=
-\frac{(\py+i)B_i}{2(i+1)}.
$$
Substituting this expression into \eqref{eq:first-point-rec2} with index $i+1$, we obtain
$$
(\py-i)(\py-i-2)B_i=0.
$$
If $i\neq0,p-2$, both factors are invertible, and hence $B_i=0$. For $i=0$ or $i=p-2$, one of the factors is equal to $\py$, while the other is invertible. Hence, $\py B_i=0$. Since the kernel of $\py$ in $\kk[y]/(y^p)$ consists of constants, we have
$$
B_0=\beta,\qquad B_{p-2}=\alpha,
\qquad \alpha,\beta\in\kk.
$$
It follows that
$$
f_1=-\alpha x^{p-1},
\qquad
f_2=\beta+\alpha x^{p-2}.
$$
Direct substitution into \eqref{eq:stabilizer-first-point} shows that all these pairs are solutions. Thus, $\dim L_{\eta_{0,1}}=2$.

\medskip

\textit{Case $a\neq0$.}
After multiplying the form by $a^{-1}$, set
$$
t=\frac ba,
\qquad
\eta_t=(t+x^{p-1}y)\dd x+(1+tx)\dd y.
$$
Introduce the notation
$$
g=t+x^{p-1}y,
\qquad
Q=1+tx,
\qquad
s=x^{p-1},
\qquad
Y_t=Q\px-g\py.
$$
Since $Q^p=1$, the element $Q$ is invertible in $O_2$. Therefore, the change of unknowns
$$
f_1=QA,\qquad f_2=B-gA
$$
is invertible. We have
$$
\eta_t(D)=QB,
\qquad
\dd\eta_t=(t-s)\,\dd x\wedge\dd y,
$$
and also
$$
\diver D=Y_t(A)+(t-s)A+\py B.
$$
By Cartan's formula
$$
\mathcal L_D\eta_t
=\dd(\eta_t(D))+\iota_D(\dd\eta_t),
$$
where $\iota_D$ denotes contraction with $D$. Hence, we obtain
$$
D\circ\eta_t
=
\bigl(Y_t(B)+sB\bigr)\dd x
+
\bigl(Y_t(A)+2(t-s)A+2\py B\bigr)\eta_t.
$$
Since the coefficient of $\dd y$ in $\eta_t$ is the invertible element $Q$, the equation $D\circ\eta_t=0$ is equivalent to the system
\begin{equation}
\label{eq:AB-system}
\begin{cases}
Y_t(B)+sB=0,\\
Y_t(A)+2(t-s)A+2\py B=0.
\end{cases}
\end{equation}

Write
$$
B=\sum_{j=0}^{p-1}B_jy^j,
\qquad
B_j\in C:=\kk[x]/(x^p).
$$
The first equation in \eqref{eq:AB-system} gives
\begin{equation}
\label{eq:B-recursion}
L_j(B_j)=t(j+1)B_{j+1},
\qquad
0\leq j\leq p-1,\quad B_p=0,
\end{equation}
where
$$
L_j(q)=Q\px q+(1-j)sq.
$$

We study the kernel of $L_j$. For $q=\sum_{i=0}^{p-1}q_ix^i$, the equation $L_j(q)=0$ at the powers $x^i$, $0\leq i\leq p-2$, gives
$$
(i+1)q_{i+1}+tiq_i=0.
$$
Successively, we obtain $q_1=\cdots=q_{p-1}=0$, while the coefficient of $x^{p-1}$ gives $(1-j)q_0=0$. Hence,
$$
\ker L_j=
\begin{cases}
\kk,&j=1,\\
0,&j\neq1.
\end{cases}
$$
Since $C$ is finite-dimensional, $L_j$ is invertible for $j\neq1$.

Proceeding in \eqref{eq:B-recursion} from $j=p-1$ to $j=0$, we obtain
$$
B_{p-1}=\cdots=B_2=0,
\qquad
B_1=\beta\in\kk.
$$
The coefficient $B_0$ is uniquely determined by the equation
$
L_0(B_0)=t\beta.
$
Thus, $B$ depends on exactly one arbitrary parameter $\beta$.

Now write
$$
A=\sum_{j=0}^{p-1}A_jy^j,
\qquad A_j\in C.
$$
The second equation in \eqref{eq:AB-system} is equivalent to the system
\begin{equation}
\label{eq:A-recursion}
M_j(A_j)=t(j+1)A_{j+1}-2(j+1)B_{j+1},
\quad
0\leq j\leq p-1,\quad A_p=0,
\end{equation}
where
$$
M_j(q)=Q\px q+2tq-(j+2)sq.
$$

Let $M_j(q)=0$, where $q=\sum_{i=0}^{p-1}q_ix^i$. The coefficients of $x^i$, $0\leq i\leq p-2$, give
$$
(i+1)q_{i+1}+t(i+2)q_i=0.
$$
Hence,
$$
q_i=(i+1)(-t)^i q_0,
\qquad 0\leq i\leq p-1.
$$
In particular, $q_{p-1}=0$. Then the coefficient of $x^{p-1}$ gives $(j+2)q_0=0$. Taking into account the expansion
$$
Q^{-2}=Q^{p-2}
=\sum_{i=0}^{p-2}(i+1)(-t)^ix^i
$$
in $C$, we obtain
$$
\ker M_j=
\begin{cases}
\kk Q^{-2},&j=p-2,\\
0,&j\neq p-2.
\end{cases}
$$
Hence, $M_j$ is invertible for $j\neq p-2$.

From \eqref{eq:A-recursion} for $j=p-1$, we obtain $A_{p-1}=0$. For $j=p-2$, the right-hand side is zero, since $A_{p-1}=B_{p-1}=0$. Therefore,
$$
A_{p-2}=\alpha Q^{-2},
\qquad \alpha\in\kk.
$$
All subsequent coefficients $A_{p-3},\ldots,A_0$ are uniquely determined by $\alpha,\beta$, since the corresponding operators $M_j$ are invertible.

Thus, the solutions of \eqref{eq:AB-system} are parametrized by two independent parameters $\alpha,\beta$. The change $(f_1,f_2)\leftrightarrow(A,B)$ is invertible, and therefore $\dim L_{\eta_t}=2$. All the above computations are also valid for $t=0$ and $p=3$.
\end{proof}

\begin{corollary}
\label{index}
We have $\ind L=2$. All nonzero forms $\eta_{a,b}$ are regular.
\end{corollary}

\begin{proof}
By Theorem~\ref{independence}, there exists a nonempty open subset $U\subseteq L^*$ on which the differentials $\dd I_1,\dd I_2$ are linearly independent. For every $\xi\in U$, both differentials belong to $L_\xi$, and therefore $\dim L_\xi\geq2$. The set $V$ of forms with minimal stabilizer dimension is also nonempty and open: it is the set of points at which the matrix $B_\xi$ has maximal rank. Since the affine space $L^*$ is irreducible, $U\cap V\neq\varnothing$. For $\xi\in U\cap V$, we obtain
$$
\ind L=\dim L_\xi\geq2.
$$
On the other hand, by Lemma~\ref{regular-plane}, there exist forms with stabilizer of dimension $2$. Hence, $\ind L=2$, and all nonzero $\eta_{a,b}$ are regular.
\end{proof}

\subsection{Codimension of the singular locus}

Denote
$$
(L^*)_{\mathrm{reg}}
=
\{\xi\in L^*\mid\dim L_\xi=2\}
$$
and
$$
\Sigma=(L^*)_{\mathrm{sing}}
=
\{\xi\in L^*\mid\dim L_\xi>2\}.
$$
Let $N=\dim L=2p^2$. In a fixed basis of $L$, the entries of the matrix $B_\xi$ are linear functions of the coordinates of $\xi$. By Corollary~\ref{index}, the maximal rank of this matrix is $N-2$. Therefore, $\Sigma$ is defined by the vanishing of all minors of order $N-2$. These minors are homogeneous, and hence $\Sigma$ is a closed conical subset of $L^*$.

\begin{corollary}
\label{singular-codim}
We have
$
\codim_{L^*}\Sigma\geq2.
$
\end{corollary}

\begin{proof}
The forms $\eta_{a,b}$ form a linear subspace
$$
\Pi=\{\eta_{a,b}\mid a,b\in\kk\}\subset L^*.
$$
The free coefficients of its components are $b$ and $a$, respectively, so the parametrization $(a,b)\mapsto\eta_{a,b}$ is injective and $\dim\Pi=2$. By Lemma~\ref{regular-plane} and Corollary~\ref{index},
$
\Pi\cap\Sigma=\{0\}.
$
Moreover, $0\in\Sigma$, since $L_0=L$. Let $C$ be an irreducible component of $\Sigma$. It is also conical. Indeed, the closure of the image of $\kk^\times\times C$ under scalar multiplication is an irreducible subset of $\Sigma$ containing $C$, and therefore coincides with $C$. Since $C$ is closed, we have $0\in C$, and hence
$
C\cap\Pi=\{0\}.
$
Now, by the affine dimension theorem for intersections \cite[Ch.~I, Prop.~7.1]{Hartshorne1977}, we obtain
$$
0=\dim(C\cap\Pi)
\geq
\dim C+\dim\Pi-\dim L^*
=
\dim C+2-N.
$$
Hence, $\dim C\leq N-2$. This holds for every irreducible component of $\Sigma$, which proves the statement.
\end{proof}


\section{Generators and structure of the algebra of symmetric invariants}
\label{sec:generation}

After constructing $I_1,I_2$ and studying regular coadjoint forms, we prove that these invariants generate $S(L)^L$ over $S(L)^p$. For this purpose, we compare the Jacobian form $\dd I_1\wedge\dd I_2$ with the Pfaffian form constructed from the structure matrix of $L$. The equality of the degrees of their coefficients will allow us to identify the Jacobian locus with the set of nonregular coadjoint forms. We then apply Skryabin's theorem and obtain a system of generators, a free basis over $S(L)^p$, and defining relations for the algebra of invariants.

\subsection{The Jacobian locus and the Pfaffian form}

To relate the linear dependence of the differentials of the invariants to the degeneracy of the form $B_\xi$, we compare $dI_1\wedge dI_2$ with the Pfaffian form constructed from the structure matrix of the algebra $L$.

Set
$
\mathcal J=\dd I_1\wedge\dd I_2
$
and consider the Jacobian locus
$$
J=
\{\xi\in L^*\mid
\dd_\xi I_1,\dd_\xi I_2
\text{ are linearly dependent}\}.
$$
To apply Skryabin's theorem, we need to establish the inequality $\codim_{L^*}J\geq2$.

\begin{theorem}
\label{jacobian-locus}
The Jacobian locus coincides with the set of nonregular coadjoint forms:
$
J=\Sigma.
$
In particular, $\codim_{L^*}J\geq2$.
\end{theorem}

\begin{proof}
Choose a basis $e_1,\ldots,e_N$ of the algebra $L$, where $N=2p^2$, and denote by $\xi_1,\ldots,\xi_N$ the corresponding linear coordinates on $L^*$. The matrix of the bilinear form $B_\xi$ has the form
$$
\mathcal K(\xi)
=
\bigl(\xi([e_i,e_j])\bigr)_{1\leq i,j\leq N}.
$$
Its maximal rank is equal to $N-2$. Set
$
r=(N-2)/2=p^2-1.
$
For $i<j$, denote by $P_{ij}$ the Pfaffian of the principal submatrix of order $N-2$ obtained from $\mathcal K$ by deleting the $i$-th and $j$-th rows and columns. Every nonzero $P_{ij}$ is a homogeneous polynomial of degree $r$. We understand Pfaffians according to their combinatorial polynomial definition, which does not require division by factorials and is therefore valid in characteristic $p$. Introduce the polynomial $2$-form
$$
\mathcal P
=
\sum_{i<j}(-1)^{i+j}P_{ij}\,
\dd\xi_i\wedge\dd\xi_j.
$$
Let $\widetilde{\mathcal K}$ be the skew-symmetric matrix defined by
$$
\widetilde{\mathcal K}_{ij}=(-1)^{i+j}P_{ij}
\quad(i<j),
\qquad
\widetilde{\mathcal K}_{ji}
=-\widetilde{\mathcal K}_{ij},
\qquad
\widetilde{\mathcal K}_{ii}=0.
$$
For this Pfaffian adjugate, the polynomial identity
$$
\mathcal K\widetilde{\mathcal K}
=
\widetilde{\mathcal K}\mathcal K
=
\Pf(\mathcal K)I_N
$$
holds; see, for example, \cite{BuckleyKosir2011}. This is an identity with integer coefficients, and therefore it remains valid after passing to characteristic $p$.

Since the maximal rank of $\mathcal K(\xi)$ is equal to $N-2$, its determinant is the zero polynomial. From the equality $\det\mathcal K=\Pf(\mathcal K)^2$ and the fact that $R$ is an integral domain, it follows that $\Pf(\mathcal K)=0$. Hence,
$$
\mathcal K\widetilde{\mathcal K}
=
\widetilde{\mathcal K}\mathcal K
=0.
$$
We use the standard property of skew-symmetric matrices: a matrix of rank $2s$ over a field of characteristic different from $2$ has a nonsingular principal submatrix of order $2s$. This follows by inductively extracting nonsingular principal blocks of order $2$. Therefore, if $\xi$ is regular, at least one $P_{ij}(\xi)$ is nonzero. Hence,
$$
\widetilde{\mathcal K}(\xi)\neq0,
\qquad
\operatorname{Im}\widetilde{\mathcal K}(\xi)
\subseteq\ker\mathcal K(\xi).
$$
A nonzero skew-symmetric matrix has rank at least $2$, while $\dim\ker\mathcal K(\xi)=2$. Thus,
$$
\operatorname{Im}\widetilde{\mathcal K}(\xi)
=\ker\mathcal K(\xi).
$$

Under the identification $T_\xi^*L^*\simeq L$, the differential $\dd\xi_i$ corresponds to $e_i$, so $\mathcal P(\xi)$ can be regarded as an element of $\bigwedge^2L$. The matrix of its coefficients is $\widetilde{\mathcal K}(\xi)$. Choosing a basis adapted to $\ker\mathcal K(\xi)$, from the preceding equality we obtain
$$
0\neq\mathcal P(\xi)
\in\bigwedge\nolimits^2\ker\mathcal K(\xi).
$$
This exterior square is one-dimensional. Moreover, for arbitrary $\xi\in L^*$ we have
$$
\mathcal P(\xi)=0
\quad\Longleftrightarrow\quad
\rank\mathcal K(\xi)<N-2.
$$
Indeed, a nonzero $P_{ij}(\xi)$ determines a nonsingular principal submatrix of order $N-2$, while for a regular point the existence of such a submatrix has already been established. Hence, the common zero locus of all $P_{ij}$ coincides with $\Sigma$. By Corollary~\ref{singular-codim}, this set has codimension at least $2$. Since $R$ is a factorial ring, it follows that
$
\gcd\{P_{ij}\mid i<j\}=1.
$
Indeed, a common nonconstant divisor would have an irreducible factor $h$ such that $V(h)\subseteq\Sigma$. But $V(h)$ is a hypersurface of codimension $1$, which contradicts the obtained estimate.

The invariance of $I_1,I_2$ implies
$$
\dd_\xi I_1,\dd_\xi I_2
\in\ker\mathcal K(\xi).
$$
By Theorem~\ref{independence}, $\mathcal J$ is nonzero on a nonempty open subset. On its intersection with the set of regular points, $\mathcal J(\xi)$ and $\mathcal P(\xi)$ are nonzero elements of the same one-dimensional space. Therefore, over the field $\Frac R$ there exists $F\neq0$ such that
$
\mathcal J=F\mathcal P.
$
We show that $F$ is constant.

Write $F=u/v$, where $u,v\in R$, $v\neq0$, and $\gcd(u,v)=1$. Since the coefficients of $\mathcal J$ belong to $R$, the equality $v\mathcal J=u\mathcal P$ implies $v\mid uP_{ij}$ for all $i<j$. Since $u$ and $v$ are relatively prime, we have $v\mid P_{ij}$ for all $i<j$. Hence, $v\in\kk^\times$ and $F\in R$.

Compare the degrees of the coefficients with respect to the basis $\dd\xi_i\wedge\dd\xi_j$. Every nonzero coefficient of $\mathcal J$ is homogeneous of degree
$$
(\deg I_1-1)+(\deg I_2-1)
=p+\bigl(p(p-1)-1\bigr)
=p^2-1.
$$
The nonzero coefficients of $\mathcal P$ have the same degree. Choosing one of them in the equality $\mathcal J=F\mathcal P$, we obtain $\deg F=0$. Thus,
$$
\dd I_1\wedge\dd I_2
=\lambda\mathcal P,
\qquad \lambda\in\kk^\times.
$$
Their zero loci coincide, that is, $J=\Sigma$. The codimension estimate follows from Corollary~\ref{singular-codim}.
\end{proof}

\subsection{Structure of the algebra of symmetric invariants}

The obtained codimension estimate for the Jacobian locus allows us to apply Skryabin's criterion and pass from the geometric properties of $I_1,I_2$ to a global description of the algebra $S(L)^L$. We state the required form of Skryabin's theorem \cite[Theorem~5.4]{Skryabin2002}.

\begin{theorem}[Skryabin]
\label{Skryabin}
Let $\mathfrak h$ be a finite-dimensional restricted Lie algebra over $\kk$ acting restrictively by derivations on the algebra of regular functions of a smooth irreducible affine variety $X$. For $x\in X$, denote by
$$
\rho_x:\mathfrak h\longrightarrow T_xX
$$
the map induced by the action, and set
$
m=\dim X-\max_{x\in X}\rank\rho_x.
$
Let
$$
f_1,\ldots,f_m\in\kk[X]^{\mathfrak h}.
$$
If the set of points at which $\dd_xf_1,\ldots,\dd_xf_m$ are linearly dependent has codimension at least $2$, then
$$
\kk[X]^{\mathfrak h}
=\kk[X]^p[f_1,\ldots,f_m].
$$
Moreover, this algebra is a free $\kk[X]^p$-module of rank $p^m$.
\end{theorem}

Applying this theorem to the coadjoint representation of $L$ gives the main result on symmetric invariants.

\begin{theorem}
\label{main}
The following statements hold:
\begin{enumerate}[label={\rm (}\roman*\rm{)}]
\item
The algebra of symmetric invariants is generated over the subalgebra of $p$-th powers by the invariants $I_1,I_2$:
$$
S(L)^L=S(L)^p[I_1,I_2].
$$
\item
$S(L)^L$ is a free $S(L)^p$-module of rank $p^2$.
\item
The monomials
$$
I_1^aI_2^b,\qquad 0\leq a,b<p,
$$
form a basis of $S(L)^L$ over $S(L)^p$:
$$
S(L)^L
=
\bigoplus_{0\leq a,b<p}
S(L)^p I_1^aI_2^b.
$$
\end{enumerate}
\end{theorem}

\begin{proof}
Apply Theorem~\ref{Skryabin} to $X=L^*$ and $\mathfrak h=L$. The variety $L^*$ is a smooth irreducible affine space of dimension $N=2p^2$, and the natural action of $L$ on $R\simeq S(L)$ is restricted. Since $\ker\rho_\xi=L_\xi$, by Corollary~\ref{index} we have
$$
\max_{\xi\in L^*}\rank\rho_\xi=N-2,
\qquad
m=N-(N-2)=2.
$$
The invariance of $I_1,I_2$ was established in Theorems~\ref{I1-invariant}, \ref{I2-invariant}, and by Theorem~\ref{jacobian-locus} their Jacobian locus has codimension at least $2$. Thus, all conditions of Theorem~\ref{Skryabin} are satisfied. It gives
$$
R^L=R^p[I_1,I_2]
$$
and the freeness of $R^L$ over $R^p$ of rank $p^2$. Under the identification $R\simeq S(L)$, we obtain $(i)$ and $(ii)$.

Since $I_1^p,I_2^p\in S(L)^p$, every monomial in $I_1,I_2$ can be reduced to an $S(L)^p$-linear combination of monomials $I_1^aI_2^b$ with $0\leq a,b<p$. Hence, these $p^2$ monomials generate $S(L)^L$ as an $S(L)^p$-module.

After extending scalars to $\Frac(S(L)^p)$, they generate a vector space of dimension $p^2$. Therefore, they form a basis over this field and are linearly independent over $S(L)^p$. This proves $(iii)$.
\end{proof}

The explicit basis allows us to determine the relations between the generators, establish the complete intersection property, and compute the Hilbert series.

\begin{theorem}
Let
$$
B=S(L)^p,
\qquad
Q_1=I_1^p\in B,
\qquad
Q_2=I_2^p\in B.
$$
Then:
\begin{enumerate}[label={\rm (}\roman*\rm{)}]
\item
There is an isomorphism of graded $B$-algebras
$$
S(L)^L
\simeq
B[T_1,T_2]/
(T_1^p-Q_1,\ T_2^p-Q_2),
$$
where
$$
\deg T_1=p+1,
\qquad
\deg T_2=p(p-1).
$$
\item
The algebra $S(L)^L$ is a complete intersection. In particular, it is a Cohen--Macaulay ring and a Gorenstein ring.
\item
The Hilbert series of the algebra $S(L)^L$ is
$$
H_{S(L)^L}(z)
=
\frac{
(1-z^{p^2+p})(1-z^{p^3-p^2})
}{
(1-z^p)^{2p^2}
(1-z^{p+1})
(1-z^{p(p-1)})
}.
$$
\end{enumerate}
\end{theorem}

\begin{proof}
By Theorem~\ref{main}, $S(L)^L=B[I_1,I_2]$, and the monomials $I_1^aI_2^b$ with $0\leq a,b<p$ form a basis over $B$. Consider the surjective homomorphism
$$
B[T_1,T_2]\longrightarrow S(L)^L,
\qquad
T_1\longmapsto I_1,
\qquad
T_2\longmapsto I_2.
$$
It annihilates $T_1^p-Q_1$ and $T_2^p-Q_2$, and therefore induces a surjective homomorphism
$$
B[T_1,T_2]/
(T_1^p-Q_1,\ T_2^p-Q_2)
\longrightarrow S(L)^L.
$$
Successive division by these monic polynomials allows every class on the left-hand side to be written in the form
$$
\sum_{0\leq a,b<p}c_{ab}T_1^aT_2^b,
\qquad c_{ab}\in B.
$$
If its image is zero, then
$$
\sum_{0\leq a,b<p}c_{ab}I_1^aI_2^b=0.
$$
By the linear independence of these monomials, all $c_{ab}$ are zero. Hence, the homomorphism is injective. It preserves the grading, which proves $(i)$.

The ring $B[T_1,T_2]$ is a polynomial algebra over $\kk$, and hence an integral domain. Therefore, $T_1^p-Q_1$ is not a zero divisor. After factoring by this element, the polynomial $T_2^p-Q_2$ remains monic in $T_2$ and is also not a zero divisor. Hence,
$$
T_1^p-Q_1,\qquad T_2^p-Q_2
$$
form a regular sequence. By part $(i)$, this proves that $S(L)^L$ is a complete intersection. The Cohen--Macaulay and Gorenstein properties follow from the fact that it is a quotient of a polynomial ring by a regular sequence.

Finally, $B=S(L)^p$ is a polynomial algebra in $2p^2$ homogeneous generators of degree $p$, and therefore
$$
H_B(z)=\frac{1}{(1-z^p)^{2p^2}}.
$$
Using the homogeneous basis $I_1^aI_2^b$, we obtain
\begin{align*}
H_{S(L)^L}(z)
&=
H_B(z)
\left(\sum_{a=0}^{p-1}z^{a(p+1)}\right)
\left(\sum_{b=0}^{p-1}z^{bp(p-1)}\right)
=
\frac{
(1-z^{p^2+p})(1-z^{p^3-p^2})
}{
(1-z^p)^{2p^2}
(1-z^{p+1})
(1-z^{p(p-1)})
}.
\end{align*}
This proves $(iii)$.
\end{proof}

To pass to the center of the universal enveloping algebra $U(L)$, it remains to construct central elements with principal PBW symbols $I_1,I_2$. After this, the obtained generation result for symmetric invariants can be transferred to the center by means of the PBW filtration.


\section{Central elements of the universal enveloping algebra}
\label{sec:enveloping-center}

In this section, we construct central elements of the universal enveloping algebra $U(L)$ whose principal PBW symbols are the invariants $I_1,I_2$. After that, using Theorem~\ref{main}, we describe the center of $U(L)$ over its $p$-center. Throughout this section, we consider the ordinary universal enveloping algebra, rather than its restricted quotient.

\subsection{PBW filtration and standard grading}

Set
$$
U=U(L),\qquad Z=Z(U),\qquad N=\dim L=2p^2.
$$
We denote the standard PBW filtration by $\mathcal F_mU$; for $m<0$, set $\mathcal F_mU=0$. All subalgebras of $U$ will be endowed with the induced filtration. By the Poincaré--Birkhoff--Witt theorem,
$$
\operatorname{gr}U\simeq S(L).
$$
For $u\in\mathcal F_dU\setminus\mathcal F_{d-1}U$, denote by $\sigma(u)\in S^d(L)$ its principal symbol.

For a fixed basis $e_1,\ldots,e_N$ of the algebra $L$, the $p$-center has the form
$$
Z_p=\kk[e_\nu^p-e_\nu^{[p]}\mid 1\leq\nu\leq N].
$$
The restricted structure on $L$ ensures the centrality of all these elements. Their principal symbols $e_1^p,\ldots,e_N^p$ are algebraically independent, and therefore $Z_p$ is a polynomial algebra and
\begin{equation}
\label{center-gr-pcenter}
\operatorname{gr}Z_p=S(L)^p,
\qquad
\operatorname{gr}Z\subseteq S(L)^L.
\end{equation}
The latter inclusion follows from the fact that the principal symbol of a central element is annihilated by the adjoint action of $L$.

Consider the standard integer grading
$$
L=\bigoplus_{j=-1}^{2p-3}L_j,
\qquad
\deg_{\mathrm{gr}}(x^ay^b\partial_i)=a+b-1.
$$
It extends to $S(L)$ and $U$. We denote the corresponding homogeneous components by $S(L)^{\langle w\rangle}$ and $U^{\langle w\rangle}$ in order to distinguish this degree from the symmetric and PBW degrees. The standard degrees are regarded as integers, without reduction modulo $p$.

Set $s=2p-3$. Every PBW monomial of length at most $m\geq0$ has standard degree at most $ms$. Hence,
\begin{equation}
\label{center-weight-bound}
\mathcal F_mU\cap U^{\langle w\rangle}=0
\qquad\text{for }w>ms.
\end{equation}

Fix the homogeneous basis
$$
E_{ij}=x^{p-1-i}y^{p-1-j}\px,
\qquad
F_{ij}=x^{p-1-i}y^{p-1-j}\py,
\qquad 0\leq i,j<p,
$$
which corresponds to the coordinate functions $a_{ij},b_{ij}$ under the identification $R\simeq S(L)$. Order first all $E_{ij}$ and then all $F_{ij}$, in both cases lexicographically with respect to the pair $(i,j)$. Denote by
$
\operatorname{ord}:S(L)\longrightarrow U
$
the linear PBW ordering with respect to this basis:
$$
\operatorname{ord}
\left(
\prod_{i,j}a_{ij}^{\alpha_{ij}}
\prod_{i,j}b_{ij}^{\beta_{ij}}
\right)
=
\prod_{i,j}^{\mathrm{lex}}E_{ij}^{\alpha_{ij}}
\prod_{i,j}^{\mathrm{lex}}F_{ij}^{\beta_{ij}}.
$$
It preserves the standard grading and satisfies $\sigma(\operatorname{ord}(F))=F$ for every nonzero homogeneous $F\in S(L)$. At the same time, $\operatorname{ord}$ is not, in general, a homomorphism of $L$-modules.

\begin{lemma}
\label{center-weights}
The invariants $I_1,I_2$ are homogeneous with respect to the standard grading, and
$$
I_i\in S^{d_i}(L)\cap S(L)^{\langle w_i\rangle},
\qquad i=1,2,
$$
where
$$
\begin{aligned}
d_1&=p+1,
& w_1&=2p(p-2),\\
d_2&=p(p-1),
& w_2&=2p(p-1)(p-2).
\end{aligned}
$$
\end{lemma}

\begin{proof}
The coordinates $a_{ij},b_{ij}$ correspond to basis elements of standard degree $2p-3-i-j$. Consider a differential monomial in $g_1,g_2$ having degree $d$ in the coefficients and total differentiation order $q$. In each of its nonzero contributions to the coefficient of $x^{p-1}y^{p-1}$, the sum of the indices of all coordinate factors is equal to $2(p-1)+q$. Hence, the corresponding monomial in $S^d(L)$ has standard degree
\begin{equation}
\label{center-differential-weight}
(2p-3)d-2(p-1)-q.
\end{equation}
After applying the Leibniz rule, every term of $\Omega_p$ has degree $p$ in the coefficients and total differentiation order $p-2$. Therefore, for $c\Omega_p$ we have $d=p+1$, $q=p-1$, while for $\Omega_p^{p-1}$ we have
$$
d=p(p-1),\qquad q=(p-1)(p-2).
$$
Substitution into \eqref{center-differential-weight} gives the required values $w_1,w_2$.
\end{proof}

\subsection{Hopf operators and lifting of invariants}

The construction in this subsection is of a more general nature. Let $\mathfrak g$ be a finite-dimensional integer-graded Lie algebra over a field of characteristic $p>2$, and let $\mathcal U=U(\mathfrak g)$. For its PBW filtration and integer grading, we use the same notation as above. Algebraic closedness of the field and a restricted structure on $\mathfrak g$ are not required here.

On $\mathcal U$, consider the standard Hopf algebra structure with comultiplication
$$
\Delta_{\mathcal U}(e)=e\otimes1+1\otimes e,
\qquad e\in\mathfrak g.
$$
For an integer $r\geq1$, denote by $\Delta_{\mathcal U}^{(r)}:\mathcal U\to\mathcal U^{\otimes r}$ the iterated comultiplication, and by
$$
\mu^{(r)}:\mathcal U^{\otimes r}\longrightarrow\mathcal U,
\qquad
u_1\otimes\cdots\otimes u_r\longmapsto u_1\cdots u_r,
$$
the linear multiplication map. Define the operator
$$
\Psi_r=\mu^{(r)}\circ\Delta_{\mathcal U}^{(r)}.
$$
This is a linear operator which, in general, is not an algebra homomorphism.

\begin{lemma}
\label{center-Psi-properties}
The operator $\Psi_r$ preserves the PBW filtration and the integer grading. Moreover,
\begin{equation}
\label{eq:center-Psi-equivariance}
[e,\Psi_r(u)]=\Psi_r([e,u]),
\qquad e\in\mathfrak g,\quad u\in\mathcal U,
\end{equation}
and on the $m$-th associated graded component it acts by the formula
\begin{equation}
\label{eq:center-Psi-symbol}
\operatorname{gr}_m\Psi_r
=r^m\operatorname{id}_{S^m(\mathfrak g)}.
\end{equation}
\end{lemma}

\begin{proof}
Comultiplication and multiplication are compatible with the PBW filtrations and integer gradings, which proves the first statement. Since the elements of $\mathfrak g$ are primitive, comultiplication is equivariant with respect to the adjoint action on $\mathcal U$ and the diagonal adjoint action on $\mathcal U^{\otimes r}$. The map $\mu^{(r)}$ is also equivariant, since $\ad e$ is a derivation. This gives \eqref{eq:center-Psi-equivariance}. For a product $v_1\cdots v_m$, $v_i\in\mathfrak g$, comultiplication distributes each of the $m$ factors among the $r$ tensor positions. This gives $r^m$ terms. After applying $\mu^{(r)}$, the principal symbol of each term is equal to the commutative product $v_1\cdots v_m$. This proves \eqref{eq:center-Psi-symbol}.
\end{proof}

Choose an integer $r$, $1<r<p$, whose class generates the group $\mathbb F_p^\times$, and denote this class in the base field by $\lambda$. For an integer $d\geq0$, set
$$
\mathcal Q_d
=
\prod_{j=1}^{p-2}
\frac{\Psi_r-\lambda^{d-j}\operatorname{id}}
{\lambda^d-\lambda^{d-j}}.
$$
All denominators are nonzero, since the order of $\lambda$ is $p-1$ and $1\leq j\leq p-2$.

\begin{lemma}
\label{center-Q-properties}
The operator $\mathcal Q_d$ preserves the PBW filtration and the integer grading and commutes with the adjoint action of $\mathfrak g$. On the $d$-th associated graded component, it acts as the identity. Moreover,
$$
\mathcal Q_d(\mathcal F_{d-1}\mathcal U)
\subseteq\mathcal F_{d-p+1}\mathcal U.
$$
\end{lemma}

\begin{proof}
The first statements follow from Lemma~\ref{center-Psi-properties}. On $S^d(\mathfrak g)$, every factor in $\mathcal Q_d$ acts by multiplication by
$$
\frac{\lambda^d-\lambda^{d-j}}
{\lambda^d-\lambda^{d-j}}=1.
$$
For $m\geq0$, we have
$$
(\Psi_r-\lambda^m\operatorname{id})
(\mathcal F_m\mathcal U)
\subseteq\mathcal F_{m-1}\mathcal U.
$$
All factors in $\mathcal Q_d$ commute, since they are polynomials in the same operator. Apply them successively for $j=1,2,\ldots,p-2$. Each successive factor lowers the current upper bound of the PBW degree by one, and therefore we obtain
$$
(d-1)-(p-2)=d-p+1.
$$
If this bound becomes negative, the result is zero by the convention $\mathcal F_m\mathcal U=0$ for $m<0$. For $d=0$, the required inclusion is obvious.
\end{proof}

Now let
$$
\mathfrak g=\bigoplus_{j=a}^{b}\mathfrak g_j,
\qquad a\leq b,\quad b\geq0.
$$
Choose an ordered homogeneous basis. Denote by
$
\operatorname{ord}_{\mathfrak g}:S(\mathfrak g)\longrightarrow\mathcal U
$
the corresponding linear PBW ordering. For $m\geq0$, we have the estimate
$$
\mathcal F_m\mathcal U\cap\mathcal U^{\langle v\rangle}=0
\qquad\text{for }v>bm.
$$
The condition $b\geq0$ also takes into account monomials of length smaller than $m$, including the unit.

\begin{theorem}
\label{center-lifting-criterion}
Let
$$
0\neq F\in S^d(\mathfrak g)^{\mathfrak g}
\cap S(\mathfrak g)^{\langle w\rangle},
\qquad d\geq0,
$$
and suppose that
$
w+a>b(d-p+1).
$
Then the element
$$
z_F=\mathcal Q_d(\operatorname{ord}_{\mathfrak g}(F))
$$
belongs to $Z(U(\mathfrak g))$ and satisfies $\sigma(z_F)=F$.
\end{theorem}

\begin{proof}
Set $u=\operatorname{ord}_{\mathfrak g}(F)$. Then
$$
u\in\mathcal F_d\mathcal U
\cap\mathcal U^{\langle w\rangle},
\qquad \sigma(u)=F.
$$
By Lemma~\ref{center-Q-properties}, we have $\sigma(z_F)=F$.

Let $e\in\mathfrak g_j$ be homogeneous. The invariance of $F$ means that $[e,u]\in\mathcal F_{d-1}\mathcal U$. From the equivariance of $\mathcal Q_d$ and the same lemma, we obtain
$$
[e,z_F]=\mathcal Q_d([e,u])
\in\mathcal F_{d-p+1}\mathcal U
\cap\mathcal U^{\langle w+j\rangle}.
$$
If $d-p+1<0$, this space is zero. If $d-p+1\geq0$, then
$$
w+j\geq w+a>b(d-p+1),
$$
and the preceding degree estimate again gives $[e,z_F]=0$. By linearity, this holds for all $e\in\mathfrak g$. Since $\mathfrak g$ generates $\mathcal U$, the element $z_F$ is central.
\end{proof}

For the standard grading of $L=W_2$, we may take $a=-1$, $b=2p-3$. Hence, a sufficient condition for central lifting takes the form
$$
w-1>(2p-3)(d-p+1).
$$
Below, the operators $\Psi_r,\mathcal Q_d$ will be applied specifically to $U=U(L)$.

\subsection{Central lifts for $p\geq5$}

We apply the obtained central lifting criterion to the previously constructed invariants $I_1$ and $I_2$, beginning with the case $p\geq5$, where the corresponding degree estimates hold without additional exceptions.

\begin{theorem}
Let $p\geq5$. Then the elements
\begin{equation}
\label{center-lifts-large-p}
z_1=\mathcal Q_{p+1}(\operatorname{ord}(I_1)),
\qquad
z_2=\mathcal Q_{p(p-1)}(\operatorname{ord}(I_2))
\end{equation}
belong to $Z$ and have principal symbols
$$
\sigma(z_1)=I_1,\qquad \sigma(z_2)=I_2.
$$
Their PBW degrees are $p+1$ and $p(p-1)$, respectively.
\end{theorem}

\begin{proof}
We use Lemma~\ref{center-weights}. For $I_1$, we have $d_1-p+1=2$, and therefore
$$
\begin{aligned}
w_1-1-(2p-3)(d_1-p+1)
&=2p^2-8p+5=2(p-2)^2-3\geq15>0.
\end{aligned}
$$
For $I_2$, we have $d_2-p+1=(p-1)^2$ and
$$
\begin{aligned}
w_2-1-(2p-3)(d_2-p+1)
&=(p-1)(p-3)-1=(p-2)^2-2\geq7>0.
\end{aligned}
$$
Thus, the conditions of Theorem~\ref{center-lifting-criterion} are satisfied for both invariants.
\end{proof}

\subsection{Central lifts in characteristic $3$}

In this subsection, assume $p=3$. Then
$$
E_{ij}=x^{2-i}y^{2-j}\px,
\qquad
F_{ij}=x^{2-i}y^{2-j}\py,
\qquad 0\leq i,j\leq2.
$$
We use the PBW order fixed above: first all $E_{ij}$, then all $F_{ij}$, lexicographically with respect to $(i,j)$.

Denote by $\mathsf{s}$ the standard antipode of $U$:
$$
\mathsf{s}(e)=-e,\qquad
\mathsf{s}(uv)=\mathsf{s}(v)\mathsf{s}(u).
$$
It preserves the standard grading and satisfies
$$
\mathsf{s}^2=\operatorname{id},
\qquad
\mathsf{s}([e,u])=[e,\mathsf{s}(u)].
$$
On the $m$-th associated graded component, the antipode acts by multiplication by $(-1)^m$.

Set
$$
C_i=\frac12\left(
\operatorname{ord}(I_i)+
\mathsf{s}(\operatorname{ord}(I_i))
\right),
\qquad i=1,2.
$$
Since $\deg I_1=4$, $\deg I_2=6$, we have
$$
\sigma(C_1)=I_1,\qquad
\sigma(C_2)=I_2,\qquad
\mathsf{s}(C_i)=C_i.
$$
For brevity, set
$$
P=E_{00}=x^2y^2\px,\qquad
Q=F_{00}=x^2y^2\py.
$$
The elements $P,Q$ commute with each other.

\begin{lemma}
\label{center-small-p-commutators}
In characteristic $3$, for every $D\in L$ the equalities
$$
[D,C_1]=-[D,PQ],
\qquad
[D,C_2]=[D,P^2Q^2]
$$
hold.
\end{lemma}

\begin{proof}
First, we reduce the verification to four elements of $L$. Let $d_1=4$, $d_2=6$. The invariance of $I_i$ gives
$$
[D,C_i]\in\mathcal F_{d_i-1}U.
$$
At the same time, $\mathsf{s}([D,C_i])=[D,C_i]$. On the associated graded component of odd degree $d_i-1$, the antipode acts by multiplication by $-1$. Since $2\neq0$, this component of the commutator is zero. Hence,
\begin{equation}
\label{center-small-p-degree-drop}
[D,C_1]\in\mathcal F_2U,
\qquad
[D,C_2]\in\mathcal F_4U.
\end{equation}

By Lemma~\ref{center-weights}, the standard degrees of $C_1,C_2$ are $6$ and $12$. For $D\in L_j$, $j\geq1$, the degrees of the corresponding commutators are at least $7$ and $13$. Since $s=3$, from \eqref{center-weight-bound} and \eqref{center-small-p-degree-drop} it follows that
$$
[L_j,C_1]=[L_j,C_2]=0,\qquad j\geq1.
$$

For $h_x=x\px$, $h_y=y\py$, the map $\operatorname{ord}$ is compatible with the adjoint action: all $E_{ij},F_{ij}$ are eigenvectors of $\ad h_x,\ad h_y$. From the invariance of $I_i$ and the equivariance of the antipode, we obtain
$$
[h_x,C_i]=[h_y,C_i]=0.
$$
Since
$$
L_{-1}=\kk\px\oplus\kk\py,
\qquad
L_0=\kk h_x\oplus\kk h_y
\oplus\kk y\px\oplus\kk x\py,
$$
it remains to consider $D=\px,\py,y\px,x\py$.

For these elements, we compute the commutators using the formulas
$$
I_1=\kap\bigl((\px g_2-\py g_1)\Delta\bigr),
\qquad
I_2=\kap(\Delta^2),
$$
where $\Delta$ is defined in \eqref{Delta}. First, we expand the expressions in the coefficients $a_{ij},b_{ij}$ and apply $\operatorname{ord}$. We then use \eqref{bracket} and the rules
$$
[D,v_1\cdots v_m]
=\sum_{\ell=1}^{m}
v_1\cdots v_{\ell-1}[D,v_\ell]
v_{\ell+1}\cdots v_m,
$$
$$
\mathsf{s}(v_1\cdots v_m)=(-1)^m v_m\cdots v_1,
\qquad
e_je_i=e_ie_j+[e_j,e_i]\quad(e_i<e_j).
$$
The last rule gives a finite algorithm for reduction to PBW order: in the reordered product, the number of inversions decreases, while the commutator term has smaller length. All computations are performed over $\mathbb F_3$.

For example, for $u_1=\operatorname{ord}(I_1)$, after PBW ordering we obtain
$$
\begin{aligned}
H:=[y\px,u_1]
={}&P^2E_{12}+PE_{01}E_{11}-PE_{02}E_{10}-PE_{10}F_{11}-PE_{20}F_{01}+PF_{10}F_{20}\\
&-E_{01}^2E_{10}+E_{01}E_{10}F_{10}
-E_{01}E_{20}Q+E_{10}E_{11}Q.
\end{aligned}
$$
Applying the antipode and the same reorderings gives $\mathsf{s}(H)=-H-P^2$. Therefore, in characteristic $3$,
$$
[y\px,C_1]
=\frac12\bigl(H+\mathsf{s}(H)\bigr)
=-\frac12P^2=P^2.
$$
The complete result of the computations for the four elements is
\begin{equation}
\label{center-small-p-table}
\begin{array}{c|c|c}
D &[D,C_1]&[D,C_2]\\ \hline
\px
&PF_{10}+E_{10}Q
&P^2QF_{10}+PE_{10}Q^2
\\[1mm]
\py
&PF_{01}+E_{01}Q
&P^2QF_{01}+PE_{01}Q^2
\\[1mm]
y\px
&P^2
&P^3Q
\\[1mm]
x\py
&Q^2
&PQ^3
\end{array}
\end{equation}

On the other hand, directly from the commutator in $L$, we have
$$
\begin{array}{c|c|c}
D &[D,P]&[D,Q]\\ \hline
\px&-E_{10}&-F_{10}\\
\py&-E_{01}&-F_{01}\\
y\px&0&-P\\
x\py&-Q&0
\end{array}
$$
All elements on the right-hand sides commute with $P,Q$. By the Leibniz rule, taking into account $2=-1$, the second column of \eqref{center-small-p-table} is equal to $-[D,PQ]$, while the third is equal to $[D,P^2Q^2]$.

For $D\in L_j$, $j\geq1$, the commutators with $P,Q$ vanish by the standard grading. Also,
$$
[h_x,PQ]=[h_y,PQ]=0,
\qquad
[h_x,P^2Q^2]=[h_y,P^2Q^2]=0.
$$
Together with the preceding verifications, this proves the statement for all $D\in L$.
\end{proof}

Thus, the preceding lemma explicitly describes the centrality defects of the elements $C_1,C_2$ and shows that they are exactly compensated by the terms $PQ$ and $P^2Q^2$; this leads to central lifts of the invariants $I_1,I_2$ in characteristic $3$.

\begin{theorem}
In characteristic $3$, the elements
\begin{equation}
\label{center-lifts-p3}
z_1=C_1+PQ,\qquad
z_2=C_2-P^2Q^2
\end{equation}
belong to $Z$ and have principal symbols
$$
\sigma(z_1)=I_1,\qquad \sigma(z_2)=I_2.
$$
Their PBW degrees are $4$ and $6$, respectively.
\end{theorem}

\begin{proof}
Centrality follows from Lemma~\ref{center-small-p-commutators}. The corrections $PQ$ and $P^2Q^2$ have PBW degrees $2$ and $4$, and therefore do not change the principal symbols.
\end{proof}

\subsection{Description of the center over the $p$-center}

For all $p>2$, we denote by $z_1,z_2$ the elements defined by formulas \eqref{center-lifts-large-p} for $p\geq5$ and \eqref{center-lifts-p3} for $p=3$. Thus,
\begin{equation}
\label{center-lifts-symbols}
z_1,z_2\in Z,\qquad
\sigma(z_1)=I_1,\qquad
\sigma(z_2)=I_2.
\end{equation}

\begin{theorem}
Let $\kk$ be an algebraically closed field of characteristic $p>2$. Then:
\begin{enumerate}[label={\rm (}\roman*\rm{)}]
\item
The center of the universal enveloping algebra is generated over the $p$-center by the elements $z_1,z_2$:
$$
Z(U(L))=Z_p[z_1,z_2].
$$
\item
$Z(U(L))$ is a free $Z_p$-module of rank $p^2$, and the monomials $z_1^az_2^b$, $0\leq a,b<p$, form its basis:
$$
Z(U(L))
=\bigoplus_{0\leq a,b<p}Z_p\,z_1^az_2^b.
$$
\item
For the induced PBW filtration, we have
$$
\operatorname{gr}Z(U(L))=S(L)^L.
$$
\end{enumerate}
\end{theorem}

\begin{proof}
Set $B=Z_p[z_1,z_2]$. By \eqref{center-lifts-symbols}, we have $B\subseteq Z$. From \eqref{center-gr-pcenter} and \eqref{center-lifts-symbols}, we obtain the chain of inclusions
$$
S(L)^p[I_1,I_2]
\subseteq\operatorname{gr}B
\subseteq\operatorname{gr}Z
\subseteq S(L)^L.
$$
By Theorem~\ref{main}, the outer algebras coincide, and therefore
$$
\operatorname{gr}B=\operatorname{gr}Z=S(L)^L.
$$
This proves $(iii)$.

We prove that the indicated monomials generate $Z$ as a $Z_p$-module. Let $0\neq z\in Z$ have PBW degree $m$. By part~$(iii)$ of Theorem~\ref{main}, its principal symbol is uniquely written in the form
$$
\sigma(z)=
\sum_{0\leq a,b<p}f_{ab}I_1^aI_2^b,
\qquad f_{ab}\in S(L)^p.
$$
The uniqueness of this decomposition and the homogeneity of the basis monomials show that every nonzero $f_{ab}$ is homogeneous of degree
$$
m-ad_1-bd_2=m-a(p+1)-bp(p-1).
$$
By \eqref{center-gr-pcenter}, choose $\widetilde f_{ab}\in Z_p$ with principal symbol $f_{ab}$; if $f_{ab}=0$, set $\widetilde f_{ab}=0$. Then
$$
z-\sum_{0\leq a,b<p}
\widetilde f_{ab}z_1^az_2^b
$$
belongs to $Z\cap\mathcal F_{m-1}U$. Induction on $m$, starting with scalars for $m=0$, proves generation over $Z_p$. In particular, $Z=B$, which gives $(i)$.

For linear independence, suppose that
$$
\sum_{0\leq a,b<p}c_{ab}z_1^az_2^b=0,
\qquad c_{ab}\in Z_p,
$$
and not all $c_{ab}$ are zero. Choose the largest PBW degree among the nonzero terms. In this degree, passing to principal symbols gives a nontrivial $S(L)^p$-linear relation among the monomials $I_1^aI_2^b$, $0\leq a,b<p$. This contradicts part~$(iii)$ of Theorem~\ref{main}. Hence, all $c_{ab}=0$, and $(ii)$ is proved.
\end{proof}

The equality $\operatorname{gr}Z(U(L))=S(L)^L$ describes the associated graded algebra of the center, but by itself it does not determine the relations between the constructed lifts $z_1,z_2$. In particular, $I_1^p,I_2^p\in S(L)^p$ does not imply that $z_1^p,z_2^p\in Z_p$. Their expansions in the obtained $Z_p$-basis may contain additional terms of lower PBW degrees. Thus, the description given here specifies generators and a free basis of the center over $Z_p$, but does not contain explicit formulas for all relations between these generators.

\section{Conclusions}
\label{sec:conclusions}

For the Witt--Jacobson algebra
$$
L=W_2=\Der_{\kk}\bigl(\kk[x,y]/(x^p,y^p)\bigr),
\qquad p>2,
$$
we constructed two symmetric invariants $I_1,I_2$ of degrees $p+1$ and $p(p-1)$ and their central lifts $z_1,z_2\in U(L)$. We established the equalities
$$
S(L)^L=S(L)^p[I_1,I_2],
\qquad
Z(U(L))=Z_p[z_1,z_2].
$$
The monomials $I_1^aI_2^b$ and $z_1^az_2^b$, $0\leq a,b<p$, form free bases over $S(L)^p$ and $Z_p$, respectively. Thus, both modules have rank $p^2$, and
$$
\operatorname{gr}Z(U(L))=S(L)^L.
$$
For the algebra of symmetric invariants, we also obtained a presentation as a complete intersection and computed its Hilbert series.

The proof combines the differential construction of invariants, the geometry of regular coadjoint forms, and filtration lifting to the enveloping algebra. In the proof of the generation of symmetric invariants, the key ingredients are a two-dimensional linear subspace of $L^*$ all of whose nonzero points are regular, the equality of the degrees of the coefficients of the Jacobian and Pfaffian forms, and Skryabin's theorem.

For central lifts, we formulated a general Hopf criterion applicable to finite-dimensional integer-graded Lie algebras without assuming a restricted structure. It combines the lowering of the PBW degree of the error by the operator $\mathcal Q_d$ with an integer-degree estimate and does not require division by $d!$. For $W_2$, its numerical condition holds for $p\geq5$. In characteristic $3$, central lifts are obtained using the antipode and explicit corrections of lower PBW degrees.

In the work of Ma and Premet~\cite{MaPremet2026}, an explicit presentation of the center by generators and relations is given. Therefore, a further task within the construction presented here is to identify precisely the generators chosen in that work with our $z_1,z_2$ and to write the corresponding relations specifically for these lifts. This task should be distinguished from the already established descriptions of the generators and the free $Z_p$-basis of the center.


\begin{thebibliography}{99}


\bibitem{PanyushevYakimova2017}
D.~I.~Panyushev and O.~S.~Yakimova,
\textit{Semi-direct products of Lie algebras and covariants},
Journal of Algebra \textbf{490} (2017), 283--315.
{doi:10.1016/j.jalgebra.2017.06.036}.


\bibitem{StradeFarnsteiner1988}
H.~Strade and R.~Farnsteiner,
\emph{Modular Lie Algebras and Their Representations},
Monographs and Textbooks in Pure and Applied Mathematics,
vol.~116, Marcel Dekker, New York, 1988.

\bibitem{Jantzen2004}
J.~C.~Jantzen,
\emph{Representations of Lie algebras in positive characteristic},
in: Representation Theory of Algebraic Groups and Quantum Groups,
Adv. Stud. Pure Math. \textbf{40} (2004), 175--218.

\bibitem{Topley2014}
L.~W.~Topley,
\textit{Invariants of centralisers in positive characteristic},
Journal of Algebra \textbf{399} (2014), 1021--1050.
{doi:10.1016/j.jalgebra.2013.11.003}.

\bibitem{Milner1975}
A.~A.~Mil'ner,
\emph{Irreducible representations of modular Lie algebras},
Math. USSR-Izv. \textbf{9} (1975), 1169--1187.

\bibitem{Krylyuk1986}
Ya.~S.~Krylyuk,
\emph{On the index of algebras of Cartan type
in finite characteristic},
Izv. Akad. Nauk SSSR Ser. Mat. \textbf{50} (1986),
no.~2, 393--412 (in Russian).


\bibitem{Yakovlev1972}
N.~N.~Yakovlev,
\emph{Center of the enveloping algebra of a Witt algebra},
Funct. Anal. Appl. \textbf{6} (1972),
no.~2, 171--172.

\bibitem{Ermolaev1975}
Yu.~B.~Ermolaev,
\emph{Computation of a central element of the universal
enveloping algebra of a Witt algebra},
Izv. Vyssh. Uchebn. Zaved. Mat. (1975),
no.~5 (156), 20--26.

\bibitem{Bedratyuk1995}
L.~P.~Bedratyuk,
\emph{Symmetric invariants of modular Lie algebras},
Ph.D. thesis, Moscow, 1995.

\bibitem{MaPremet2026}
C.~Ma and A.~Premet,
\textit{The Harish-Chandra centre and the Azumaya locus
of the second Witt--Jacobson Lie algebra},
arXiv:2611.41193 (2026).

\bibitem{Bedratyuk1993}
L.~P.~Bedratyuk,
\textit{On symmetric invariants of some modular Lie algebras},
Mat. Sb. \textbf{184} (1993), no.~9, 149--160;
English translation:
Russian Acad. Sci. Sb. Math. \textbf{80} (1995),
no.~1, 125--136.

\bibitem{Bedratyuk1994}
L.~P.~Bedratyuk,
\emph{The structure of the symmetric invariants of the Lie algebra $W_n(\mathbf m)$},
Vestnik Moskov. Univ. Ser.~1 Mat. Mekh. (1994), no.~5, 77--81;
English transl., Moscow Univ. Math. Bull. \textbf{49} (1994), no.~5


\bibitem{Skryabin2002}
S.~Skryabin,
\textit{Invariants of finite group schemes},
Journal of the London Mathematical Society
\textbf{65} (2002), no.~2, 339--360.
{doi:10.1112/S0024610701002903}.






\bibitem{Bedratyuk2011}
L.~P.~Bedratyuk,
\textit{Local homomorphisms of modular Lie algebras of Cartan type},
Matematychni Studii \textbf{35} (2011), no.~2, 115--120.
{doi:10.30970/ms.35.2.115-120}.



\bibitem{Krylyuk1984}
Ya.~S.~Krylyuk,
\emph{On the maximal degree of irreducible representations of simple
$p$-Lie algebras of Cartan type $S$ and $H$},
Mat. Sb.
\textbf{123}(165) (1984), 108--119.




\bibitem{BuckleyKosir2011}
A.~Buckley and T.~Ko\v{s}ir,
\textit{Plane curves as Pfaffians},
Ann. Sc. Norm. Super. Pisa Cl. Sci. (5)
\textbf{10} (2011), no.~2, 363--388.

\bibitem{Hartshorne1977}
R.~Hartshorne,
\textit{Algebraic Geometry},
Graduate Texts in Mathematics, Vol.~52,
Springer-Verlag, New York, 1977.

















\end{thebibliography}
\end{document}